\documentclass[11pt]{article}
\usepackage[a4paper,margin=29mm,top=25mm,bottom=26mm]{geometry}
\usepackage{amsmath,amssymb,amsthm}
\usepackage{booktabs,enumitem,microtype}
\setlist{leftmargin=*,itemsep=2pt,parsep=0pt,topsep=5pt}
\setlist[itemize]{label=$\bullet$}
\usepackage[hidelinks,pdfencoding=auto,psdextra,hyperfootnotes=false,bookmarksnumbered]{hyperref}
\hypersetup{pdftitle={The (k+2,k)-problem of Brown, Erd\H{o}s and S\'os for even k},
  pdfauthor={Clinton Camelo, Yuanpei Wang, Xiamiao Zhao},
  pdfsubject={Extremal triple systems}}
\newtheorem{theorem}{Theorem}[section]
\newtheorem{lemma}[theorem]{Lemma}
\newtheorem{claim}[theorem]{Claim}
\newtheorem{corollary}[theorem]{Corollary}

\allowdisplaybreaks[2]
\title{The $(k+2,k)$-problem of\\ Brown, Erd\H{o}s and S\'os for even $k$}
\author{%
  Clinton Camelo\textsuperscript{\hyperlink{aff-camelo}{1}}\qquad
  Yuanpei Wang\textsuperscript{\hyperlink{aff-wang}{2}}\qquad
  Xiamiao Zhao\textsuperscript{\hyperlink{aff-zhao}{3}}}
\date{}
\makeatletter
\renewcommand{\maketitle}{%
  \begin{center}
    {\LARGE\bfseries\boldmath\@title\par}
    \vspace{.8em}
    {\large\@author\par}
  \end{center}}
\makeatother

\begin{document}
\maketitle
\begingroup
\addtolength{\footnotesep}{2pt}
\makeatletter
\renewcommand{\@makefntext}[1]{%
  \raggedright\leftskip=1.5em\relax\noindent
  \llap{\@makefnmark\kern.3em}#1\par}
\makeatother
\footnotetext[1]{\hypertarget{aff-camelo}{}University of Warwick, Coventry CV4 7AL, UK.\\
  Email: \href{mailto:Clinton.Camelo@warwick.ac.uk}{\nolinkurl{Clinton.Camelo@warwick.ac.uk}}.}
\footnotetext[2]{\hypertarget{aff-wang}{}Department of Mathematics,
  Shanghai University, Shanghai 200444, P.R.~China.\\
  Email: \href{mailto:boyuan@shu.edu.cn}{\nolinkurl{boyuan@shu.edu.cn}}.}
\footnotetext[3]{\hypertarget{aff-zhao}{}Corresponding author. Department of
  Mathematical Sciences, Tsinghua University,\\
  Beijing 100084, P.R.~China. Email:
  \href{mailto:zxm23@mails.tsinghua.edu.cn}{\nolinkurl{zxm23@mails.tsinghua.edu.cn}}.}
\endgroup
\setcounter{footnote}{3}

\begin{abstract}
For a fixed even integer $k\ge8$, consider families of triples on $n$
vertices in which every $k$ triples span at least $k+3$ vertices.
Answering a question of Chao, Huang and Liu, we determine the leading
term of the maximum size of such a family. The coefficient of $n^2$ is
$3/16$ if $3\nmid k$ and $2/11$ if $k\equiv6\pmod{12}$. For multiples
of twelve, this coefficient decreases strictly to $1/6$. We give a
recurrence for these values and determine the rate of convergence.
\end{abstract}

\section{Introduction}

For integers $r,k\ge2$ and $s\ge r$, let $f^{(r)}(n;s,k)$ be the
maximum number of edges in an $r$-uniform hypergraph on $n$ vertices
in which any $k$ edges span more than $s$ vertices. Brown, Erd\H{o}s
and S\'os~\cite{BES} showed that $f^{(r)}(n;(r-t)k+t,k)$ has order
$n^t$ for fixed integers $r>t\ge2$ and $k\ge2$. Chao, Huang and Liu~\cite{CHL}
determined the leading coefficient whenever
$r\ge4$ or $k$ is odd.

It remains to consider triple systems ($r=3$, $t=2$) with $k$ even.
Brown, Erd\H{o}s and S\'os~\cite{BES} conjectured that the limit
\[
 \pi(k)=\lim_{n\to\infty}\frac{f^{(3)}(n;k+2,k)}{n^2}
\]
exists for every $k\ge2$. Delcourt and Postle~\cite{DP}
proved this conjecture. Chao, Huang and Liu~\cite{CHL}
showed that $\pi(k)=1/5$ for every
odd $k\ge3$ and $\pi(k)>1/6$ for every even $k\ge4$.

For even $k<8$ we have $\pi(2)=1/6$~\cite{BES},
$\pi(4)=7/36$~\cite{GJKKLP} and $\pi(6)=61/330$~\cite{GKLPS}.
For $k=8$, Pikhurko and Sun~\cite{PS}
proved that $\pi(8)\ge3/16$ and conjectured equality. Bodn\'ar
et al.~\cite{BPSWZ} obtained the upper bound $5053/26544$.
Liu and Wang~\cite{LW} and Wu and Peng~\cite{WP} proved the conjecture.

Chao, Huang and Liu~\cite{CHL} asked for the exact
value of $\pi(k)$ for each even $k\ge8$. The following theorem
answers their question.

\begin{theorem}\label{thm:main}
For each even integer $k\ge 8$,
\[
 \pi(k)=
 \begin{cases}
 3/16 & \text{if } 3\nmid k,\\[3pt]
 2/11 & \text{if } k\equiv 6\pmod{12},\\[3pt]
 \dfrac{2D_k+1}{12D_k+4} & \text{if }12\mid k.
 \end{cases}
\]
For $12\mid k$, the integer $D_k=\sum_{j=1}^{k/4}F(j,1)$ counts
the diamonds in the construction of Section~\ref{sec:diamond-lower}.
The recurrence in Section~\ref{sec:diamond-count} determines $F(j,\ell)$.
\end{theorem}
\par\noindent\begin{minipage}{\linewidth}
The values $3/16$ and $2/11$ each occur infinitely often. The table
gives $D_k$ and $\pi(k)$ for the first three multiples of twelve.
\begin{center}
\begin{tabular}{@{}lccc@{}}
\toprule
$k$ & $12$ & $24$ & $36$\\
\midrule
$D_k$ & $15$ & $41715$ & $1378151859$\\
$\pi(k)$ & $31/184$ & $83431/500584$ & $2756303719/16537822312$\\
\bottomrule
\end{tabular}
\end{center}
\end{minipage}
\par\medskip
The next corollary shows that the uniform lower bound $1/6$ is
sharp for even $k\ge4$.

\begin{corollary}\label{cor:asymp}
As $k\to\infty$ through multiples of twelve, $\pi(k)$ decreases
strictly to $1/6$ and
\[
 \pi(k)-\frac16=\frac1{36D_k+12}
   =\exp\left(-\frac{k}{4}\log k+O(k)\right).
\]
The set of subsequential limits of $(\pi(2m))_{m\ge1}$ is
$\{1/6,2/11,3/16\}$.
\end{corollary}

\section{Preliminaries}

Write $xy$ for $\{x,y\}$ and $xyz$ for $\{x,y,z\}$. We identify a
triple system with its edge set. For a family $S$ of triples put
$e(S)=|S|$ and $V(S)=\bigcup_{e\in S} e$. Its ground set may contain
vertices outside $V(S)$.

Fix $k\ge2$. A triple system $H$ is \emph{admissible for $k$} if
\[
 |V(S)|\ge
 \begin{cases}
 j+2 &\text{if }1\le j<k,\\
 j+3 &\text{if }j=k
 \end{cases}
 \qquad(S\subseteq H,\ e(S)=j).
\]
There is no restriction for $j>k$. A \emph{tight $j$-set} is a
family of $j\ge1$ edges on exactly $j+2$ vertices. It is a
\emph{witness} for each pair of its vertices. Let $P_j(H)$ be the
set of pairs with such a witness in $H$ and put
$P_{\le t}(H)=\bigcup_{1\le j\le t}P_j(H)$. In particular $P_1(H)$
is the shadow. We say that an edge covers a pair if it contains
it. The only tight two-sets are \emph{diamonds}
$\{xuv,yuv\}$. We call $uv$ the common pair and $xy$ the tip pair.

Delcourt and Postle~\cite{DP} proved the following result.
The extra forbidden configurations in their
definition of $g_k(n)$ are precisely $j$ edges on at most $j+1$
vertices for $2\le j<k$.
\begin{theorem}\label{dp}
If $g_k(n)$ is the maximum number of edges in an $n$-vertex system
admissible for $k$, then both limits exist and
\[
 \pi(k)=\lim_{n\to\infty}g_k(n)/n^2 .
\]
\end{theorem}

We use the packing theorem in the form given by Glock, Kim, Lichev,
Pikhurko and Sun~\cite{GKLPS}, a consequence of the
theorem of Glock, Joos, Kim, K\"uhn, Lichev and Pikhurko~\cite{GJKKLP}.
\begin{theorem}\label{packing}
For every nonempty finite $F$ admissible for $k$,
\[
 \pi(k)\ge \frac{e(F)}{2|P_{\le\lfloor k/2\rfloor}(F)|}.
\]
\end{theorem}

Indeed, for triples the excluded configurations in~\cite{GKLPS}
give just admissibility. For $1\le |S|\le k/2$, the condition
$|V(S)\cup p|\le |S|+2$ on a pair $p$ says exactly that $S$ is
tight and $p\subseteq V(S)$. Thus the set of pairs in the denominator
is the one in~\cite{GKLPS}. The bound there is on the lower limit,
which equals $\pi(k)$ by Theorem~\ref{dp}.

\newpage
\begin{lemma}\label{lem:tight}
Let $H$ be admissible for $k$.
\begin{enumerate}[label=\textup{(\roman*)},ref=(\roman*),beginpenalty=10000]
\item\label{it:join}
Let $S_1,\ldots,S_l$ be pairwise edge-disjoint tight sets in $H$,
where $l\ge1$. Suppose that for each $i>1$, at least two vertices of
$S_i$ belong to $\bigcup_{h<i}V(S_h)$. Then $\bigcup_i S_i$ spans
at most $m+2$ vertices, where $m=\sum_i e(S_i)$. In particular,
$m\ne k$. If $m<k$, the union is tight and each of these
intersections has size exactly two.
\item\label{it:common}
If tight sets $S,T$ in $H$ share an edge and $e(S\cup T)\le k$,
then $e(S\cup T)<k$, both $S\cap T$ and $S\cup T$ are tight, and
$V(S\cap T)=V(S)\cap V(T)$.
\item\label{it:outside}
Let $C$ be tight in $H$ and let $S$ be a witness in $H\setminus C$
for a pair $p$ of $V(C)$. If $e(C)+e(S)\le k$, then
$V(S)\cap V(C)=p$. If $T$ is a witness in $H\setminus C$ for a
different pair of $V(C)$ and $e(C)+e(S)+e(T)\le k$, then $S$ and
$T$ are edge-disjoint.
\end{enumerate}
\end{lemma}
\begin{proof}
For \ref{it:join}, the first set contributes $e(S_1)+2$ vertices
and each later set adds at most its number of edges. If $m=k$,
this contradicts admissibility. If $m<k$, admissibility forces
equality at each step.

For \ref{it:common}, since $V(S\cap T)\subseteq V(S)\cap V(T)$,
\[
 |V(S\cup T)|+|V(S\cap T)|
 \le |V(S)|+|V(T)|= e(S\cup T)+e(S\cap T)+4.
\]
Both families on the left are nonempty and have at most $k$ edges.
Admissibility forces equality throughout and $e(S\cup T)<k$.
In particular, $V(S\cap T)=V(S)\cap V(T)$.

For \ref{it:outside}, apply \ref{it:join} to $C,S$ to obtain the
first assertion. If $S$ and $T$ share an edge, their union is tight
by \ref{it:common} and meets $V(C)$ in at least three vertices.
Applying \ref{it:join} to $C,S\cup T$ gives a contradiction.
\end{proof}

We often indicate a union as in Lemma~\ref{lem:tight}\ref{it:join}
by the sum of the sizes of its members. Several sets may be joined
along the same pair.

\section{Lower bounds}

\subsection{A probabilistic construction}

\begin{theorem}\label{thm:lower}
For every $k\ge4$,
\[
  3\nmid k\ \Longrightarrow\ \pi(k)\ge 3/16,\qquad
  4\nmid k\ \Longrightarrow\ \pi(k)\ge 2/11.
\]
\end{theorem}
We adapt the random construction of Chao, Huang and Liu~\cite{CHL}.
We use either the three-edge
configuration of Pikhurko and Sun~\cite{PS} or two
diamonds with a common tip pair. The argument preserves divisibility
of the sizes of tight sets larger than a diamond.

Let $k\ge2$, $d\ge1$ and $\beta\ge2$ be integers. Let $V$ be
finite, $\varnothing\ne E\subseteq\binom V3$ and
$P_1(E)\subseteq J\subseteq\binom V2$. For every nonempty
$S\subseteq E$ with $|S|\le k$ require the following.
\begin{enumerate}
\item $|V(S)|\ge |S|+2$.
\item\label{it:divides} If $S$ is tight and $|S|\ge3$, then $d\mid |S|$.
\item\label{it:paid} If $S$ is tight and $|S|\le\beta$, then $\binom{V(S)}2\subseteq J$.
\end{enumerate}
When $k\ge4$ and $d\nmid k$, the first two conditions imply
admissibility for $k$.

\begin{lemma}\label{lift}
For any $\varepsilon>0$, a triple $(V,E,J)$ with these properties
can be replaced by $(V',E',J')$ satisfying the properties with
$2\beta+1$ in place of $\beta$, and
$|E'|/|J'|\ge |E|/|J|-\varepsilon$.
\end{lemma}
\begin{proof}
Discard isolated vertices and the pairs of $J$ containing them.
This can only increase the ratio. Write $s=|V|$,
$B=\binom V2\setminus J$ and $b=|B|$. If $b=0$ take the same
triple. Otherwise put $\delta=\varepsilon/|E|$. Since $|J|\ge1$,
we have $|E|/(|J|+\delta)\ge |E|/|J|-\varepsilon$.

Put $c=(b+1)/\delta$. We shall take $0<x<1$ small and then an
integer $N\ge k$ large. Put $V'=V\times[N]$, where
$[N]=\{1,\ldots,N\}$. Consider all $N^s$ maps $\phi:V\to V'$
preserving the first coordinate. Retain each of the $bN^2$ possible
pairs in the images of $B$ with probability $x$. Give each map a
coin with success probability
\[
 p=c x^{1-b}N^{2-s}.
\]
All these trials are independent. We have $p\le1$ for large $N$
since $s\ge3$. Select a map if its coin succeeds and every pair of
$\phi(B)$ is retained. If $X$ counts selected maps and $Z$ retained
pairs, then
\[
 \mathbb E X=N^spx^b=cxN^2,\qquad \mathbb E Z=bxN^2.
\]

For a family of $q$ distinct maps, $2\le q\le k$, write
\[
 h=qs-\left|\bigcup_\phi\phi(V)\right|,\qquad
 D=qb-\left|\bigcup_\phi\phi(B)\right|.
\]
Let $Y$ count all families of $2\le q\le k$ selected maps for which
\[
 h\ge2q-1,\qquad\text{or}\qquad h=2q-2\ \text{ and }\ D\le q-2 .
\]
The probability of selecting all maps of a given family is
$p^q x^{qb-D}$. There are at most $C N^t$ families using at most
$t\le ks$ vertices, for a constant $C$ depending only on $k,s$.
Indeed, choose a containing $t$-set in at most $(sN)^t$ ways.
A map is determined by its image, so at most $2^t$ maps are
available on this set, giving at most $2^{tq}$ choices for fixed $q$.

For the first type take $t=q(s-2)+1$ and bound the probability by
$p^q$. For the second take $t=q(s-2)+2$ and use
$qb-D\ge q(b-1)+2$. Hence, increasing $C$ if necessary,
\[
 \mathbb E Y\le C\sum_{q=2}^k
 \big((cx^{1-b})^q N+c^q x^2N^2\big).
\]
Choose $x$ so the terms in $N^2$ contribute less than
$xN^2/(2\delta)$, then $N$ so the linear terms do too.
Thus $\delta\mathbb E(X-Y)>\mathbb E Z$.
Fix such an outcome with $\delta(X-Y)>Z$ and delete one map
from each counted family still present. There remain
$M\ge X-Y>0$ maps and $Z<\delta M$.

By the first exclusion for $q=2$, two remaining maps share at most
two image vertices. Thus their copies of $E$ are edge-disjoint.
Let $E'$ be the union of these copies and let $J'$ consist of
all pairs lying in a remaining copy of $V$. Each such pair either
lies in the corresponding copy of $J$ or was retained. Thus
\[
 |E'|/|J'|\ge M|E|/(M|J|+Z)\ge |E|/(|J|+\delta).
\]

We check the conditions on $E'$ and $J'$. Within one copy the first
two conditions persist, and $J'$ contains all its pairs.
Now take $i\le k$ edges from $q\ge2$ copies, with $i_j>0$ edges on
vertex set $U_j$ in copy $j$. Restricting the copies to the $U_j$
cannot increase the number of repetitions, since a vertex occurring
$r$ times contributes $\max\{r-1,0\}$. Thus
\[
 \left|\bigcup_j U_j\right|\ge\sum_j|U_j|-h
 \ge i+2q-h\ge i+2.
\]
Equality forces each part to be tight and $h=2q-2$. Also every
vertex repeated in the full copies must remain in every part in
which it occurred.

In this equality case $D\ge q-1$ by the second exclusion. Join two
of the $q$ maps when their images of $B$ have a common pair. In
each component order the maps so that each after the first shares
a pair with some earlier map. Every prefix of $l$ maps then has
at least $2l-2$ repeated vertices, and at most this many by the
first exclusion. Hence each map after the first repeats exactly
two vertices and exactly one pair from its image of $B$. Since
different components share no such pair, $D$ equals $q$ minus
the number of components. Thus the graph is connected. Every part
contains a pair of its own copy of $B$, because both ends of that
pair are repeated. By condition~\ref{it:paid} each $i_j>\beta$,
so condition~\ref{it:divides} gives $d\mid i_j$. Hence $d\mid i$
and $i\ge2\beta+2$.
This verifies the three conditions for $2\beta+1$.
\end{proof}

\begin{proof}[Proof of Theorem~\ref{thm:lower}]
Fix $d\in\{3,4\}$ with $d\nmid k$. For $d=3$ start from $E=\{abc,buv,cuv\}$ on five distinct vertices and let
$J=P_1(E)$. There are eight shadow pairs. The only tight two-edge
set is $\{buv,cuv\}$, and its tip pair $bc$ belongs to $J$.
The whole system is tight with three edges. Thus all properties
hold with $\beta=2$ and $|E|/|J|=3/8$.

For $d=4$ take $E=\{auv,buv,axy,bxy\}$ on six distinct vertices
and $J=P_1(E)\cup\{ab\}$. The two diamonds have common tip pair
$ab$. They are the only tight two-edge sets. Every three edges span
all six vertices, so the only tight set of size at least three has
size four. We again have the properties for $\beta=2$, now with
$|E|/|J|=4/11$.

Write $\rho$ for the starting ratio in either construction.
Apply Lemma~\ref{lift}
a fixed number of times until $\beta\ge\lfloor k/2\rfloor$,
with total loss at most $\eta>0$. For the final system,
$P_{\le\lfloor k/2\rfloor}(E)\subseteq J$. Theorem~\ref{packing}
gives $\pi(k)\ge (\rho-\eta)/2$. Let $\eta$ tend to zero.
\end{proof}

\subsection{The diamond construction}\label{sec:diamond-lower}

We use the extension by diamonds of Chao, Huang and Liu~\cite{CHL}.
Starting with one diamond at a single edge,
we attach a diamond at each pair required by a short tight set.
The next theorem gives both the exact bound from this construction
and an estimate that does not require evaluating the recurrence.

\begin{theorem}\label{thm:even-lower}
For even $k\ge4$ put $r=\lfloor(k-2)/4\rfloor+1$ and
\[
 D=\sum_{j=1}^r F(j,1),\qquad
 N_r=\sum_{j=1}^r\binom{2j}{j-1}2^{j-1}(2j+3)^{j+1},
\]
where $F$ is given in Section~\ref{sec:diamond-count}. Then
\[
 \pi(k)\ge\frac{2D+1}{12D+4}
       =\frac16+\frac1{36D+12}\ge\frac16+\frac1{36N_r+12}.
\]
In particular $\pi(12)\ge31/184$.
\end{theorem}

Start with the \emph{root} $abc$. To attach a diamond at $p=uv$,
introduce two new vertices $x_p,y_p$ and the edges $ux_py_p,vx_py_p$.
Reserve $p$ and the five shadow pairs of the diamond. Reserve the
three root pairs and make the first attachment at $bc$. All later
attachments are at unreserved pairs.

The \emph{parents} of a diamond are the earlier diamonds that
introduced its attachment vertices, ignoring vertices of the root.
Order the diamonds by ancestry, with parents below children.
An \emph{ideal} contains all ancestors of each of its members.
Write $I_z$ for the ideal consisting of $z$ and its ancestors.
For a pair $p$ of existing vertices, let $I(p)$ be the union of $I_z$
over the diamonds $z$ that introduced an endpoint of $p$.
Thus $I_z=I(p)\cup\{z\}$ if $z$ is attached at $p$.

For $j=2,\ldots,r$, attach a diamond at every unreserved pair $p$
with $|I(p)|=j-1$. Call this step level $j$, the initial diamond
being at level one. Each level is finite. An attachment reserves
just one pair of old vertices, and every pair using one of its new
vertices has an ideal of size at least $j$. Hence the order within
a level is immaterial and later steps create no pairs of smaller ideal size.
In particular the level of $z$ is $|I_z|$.

Every nonempty set of edges spans at least two more vertices than
edges. The tight sets are precisely single edges, single diamonds,
and the root together with the diamonds of an ideal. Indeed, consider
the last diamond used. If earlier edges occur, a single edge of the
diamond adds at least two new vertices, precluding equality. Both
edges add at least two, with equality precisely when both attachment
vertices are present. After the initial attachment the earlier part
of a tight set cannot consist of just a single edge or diamond,
since all its pairs have already been reserved. Induction now gives
the description, as the vertices of the root and an ideal are the
root vertices and the two new vertices of each of its members.
Conversely, adding the diamonds of an ideal in order adds two
vertices per diamond. It follows that the system is admissible for
every even forbidden size greater than two.

Let $H$ be the resulting system and $J$ the set of reserved pairs.
We claim that
\[
 J=P_{\le k/2}(H).
\]
Each reserved pair lies in the root or in a diamond, so has a
witness of size at most two. Conversely, an unreserved pair $p$
with a witness of size at most $k/2$ must lie in the root together
with an ideal of size at most $r-1$. Thus $|I(p)|\le r-1$, and
the attachment at $p$ would have been made by level $r$.

After the first attachment we may instead repeatedly choose
\emph{any} unreserved pair witnessed by at most $k/2$ edges.
Indeed, every such step belongs
to the construction above. Its parents are already present, and
a pair of existing vertices can be a shadow pair only through the
root or the diamonds that introduced its endpoints. Thus the pair
is available at its prescribed level. Inductively this procedure
uses a subset of the finitely many prescribed diamonds. At termination
it contains every level in turn, since any missing attachment with
all parents present would still be required. Indeed, the root and
$I(p)$ witness the pair $p$ with $1+2|I(p)|\le k/2$ edges.
The labels $x_p,y_p$ identify the same construction in every order.

\subsection{Counting ideals}\label{sec:diamond-count}

An ideal of size $1\le j<r$ and the root give $2j+3$ vertices.
Considering only the reservations made by this ideal and the root,
there are $8+6(j-1)=6j+2$ reserved pairs. Indeed, the first diamond
belongs to every nonempty ideal. Each of the remaining
\[
 M_j=\binom{2j+3}{2}-(6j+2)=2j^2-j+1
\]
pairs allows exactly one diamond to be added to the ideal. Its
parents belong to the ideal and its attachment occurs by level
$j+1$. Conversely every one-element extension arises in this way.

For $1\le j\le r$ let $F(j,\ell)$ count ideals of size $j$ with
$\ell$ maximal elements. More generally, fix an ideal $B$ and let
$F_B(j,\ell)$ count ideals of size $j$ containing $B$ with
$\ell$ maximal elements \emph{outside} $B$. Thus $F=F_\varnothing$.
When $j>|B|$ the count vanishes unless $1\le\ell\le j$, since
some element outside $B$ must be maximal. We derive a common
recurrence for $|B|<j<r$.

In an ideal counted by $F_B(j,\ell)$ distinguish the $\ell$ maximal
diamonds outside $B$. Among the $M_j$ pairs the numbers meeting
the new vertices of two, one and none of these diamonds are
\[
\begin{aligned}
 n_2(j,\ell)&=4\binom{\ell}{2},\qquad
 n_1(j,\ell)=2\ell(2j+1-2\ell),\\
 n_0(j,\ell)&=M_j-n_1(j,\ell)-n_2(j,\ell).
\end{aligned}
\]
Indeed, each of the $2\ell$ new vertices can be paired with any
of the $2j+3-2\ell$ other vertices outside this group except its two
attachment vertices. No later diamond in the ideal uses that new
vertex, by maximality. Between two distinguished diamonds all four
pairs are available, and within one the pair is reserved.

A pair of type $i$ removes exactly $i$ of the distinguished diamonds
from the maximal elements and adds one. In reverse, any maximal
diamond outside $B$ can be removed, leaving an ideal containing $B$.
Counting extensions in both directions gives, for $m\ge1$,
\begin{equation}\label{eq:count-ideals}
 mF_B(j+1,m)=
 \sum_{\substack{1\le\ell\le j,\ 0\le i\le2\\m=\ell+1-i}}
 n_i(j,\ell)F_B(j,\ell).
\end{equation}
Only terms with $F_B(j,\ell)>0$ need be used. For $B=\varnothing$
the first row consists of $F(1,1)=1$ and zeros elsewhere. The
rows up to $r$ do not change when $r$ is increased.
In particular, the first column starts as follows.
\[
 \begin{array}{c|rrrrrrrrr}
 j&1&2&3&4&5&6&7&8&9\\ \hline
 F(j,1)&1&2&12&124&1904&39672&1056688&34522640&1342530816
 \end{array}
\]

For this column alone there is also a recurrence without division.
Put $A_j=\sum_\ell F(j,\ell)$ for $j\ge1$ and $A_0=M_0=1$.
Mark $h$ maximal elements of a $j$-element ideal, where
$1\le h\le j$. Deleting them gives
\[
 \sum_\ell\binom{\ell}{h}F(j,\ell)=A_{j-h}\binom{M_{j-h}}h .
\]
Indeed all the deleted diamonds have their parents in the remaining
ideal. Conversely choose $h$ distinct available pairs there. The new
diamonds use only old attachment vertices, so all are maximal and
none prevents another attachment. For the empty ideal only the
initial diamond is available. Taking alternating sums gives
\[
 (A_j,F(j,1))=\sum_{h=1}^j(-1)^{h-1}(1,h)
                    A_{j-h}\binom{M_{j-h}}h ,
\]
since the alternating sum of $\binom{\ell}{h}$ over $h\ge1$ is one
for $\ell\ge1$, and that of $h\binom{\ell}{h}$ is one for $\ell=1$
and zero for $\ell>1$.

\begin{proof}[Proof of Theorem~\ref{thm:even-lower}]
The ideals with one maximal element are exactly the $I_z$. Thus
there are $D$ diamonds, $2D+1$ edges and $6D+2$ reserved pairs.
Theorem~\ref{packing} gives the first bound. For $k=12$ we have
$r=3$ and $D=1+2+12=15$.

The recurrence also gives a short estimate. Put
$W_j=\sum_{\ell=1}^j F(j,\ell)\ell!/j^\ell$. For each term with
$F(j,\ell)>0$, its three contributions to $W_{j+1}$ divided by its
contribution to $W_j$ are bounded above by
\[
 \frac{n_0(j,\ell)}{j}\le 2j,\qquad
 \frac{n_1(j,\ell)}{\ell}\le 4j,\qquad
 \frac{j n_2(j,\ell)}{\ell(\ell-1)}=2j
\]
respectively, replacing $j+1$ by $j$ in the denominators of the
weights and omitting the last term when $\ell=1$. Hence
$W_{j+1}\le 8jW_j$, so $F(j,1)\le jW_j\le8^{j-1}j!$.
Finally $\binom{2j}{j-1}\ge2^{j-1}$ by choosing one point from
each of $j-1$ disjoint pairs, and $(2j+3)^{j+1}\ge 2^{j-1}j!$.
Thus $D\le N_r$, proving the second bound.
\end{proof}

We shall also need a bound on the number of descendants of a
diamond $x$. Write $L(x)$ for the number of diamonds $y$ with
$x\in I_y$, including $x$ itself.

\begin{lemma}\label{lem:descendants}
For $j=|I_x|\ge3$,
\[
 \frac{L(x)}{D}\le
 \max\left\{\frac{1}{F(j,1)},\frac{M_j}{F(j+1,1)}\right\}
 \le
 \begin{cases}
  4/31 & j=3,\\
  29/1904 & j\ge4 .
 \end{cases}
\]
When $j=r$, the second term in the maximum may be omitted, or
evaluated by extending the recurrence one more step.
\end{lemma}

\begin{proof}
Put $B=I_x$. If $j<r$, the only nonzero entry of $F_B$ at size
$j+1$ is $F_B(j+1,1)=M_j$. All coefficients in
\eqref{eq:count-ideals} for states occurring in either count are
nonnegative. Starting with this row, comparison with the full
count gives, for $j<n\le r$,
\[
 F_B(n,\ell)\le \frac{M_j}{F(j+1,1)}F(n,\ell).
\]
Indeed $F(n+1,1)\ge(4n-2)F(n,1)$, so the denominator is positive.
Each descendant $y$ with $|I_y|=n>j$ contributes to $F_B(n,1)$.
At size $j$ only $x$ contributes. Summing the bounds gives the
first inequality. For the second use $M_3=16$, $M_4=29$ and the
displayed values of $F(j,1)$. Since $M_{n+1}\le2M_n$ for $n\ge3$,
both ratios in the maximum decrease from $j=3$ onwards.
\end{proof}

\section{A general upper bound}\label{sec:upper}
\begin{theorem}\label{thm:upper}
Let $k\ge 8$ be even and let $H$ be admissible for $k$. Then
\[
 3|P_{\le k/2}(H)|\ge 8e(H)+
       |P_{\le k/2}(H)\setminus P_{\le 2}(H)|.
\]
In particular $\pi(k)\le 3/16$.
\end{theorem}

We first count the shadow pairs and some tip pairs. A forest
records the repetitions in this count. We shall use two further
forests to make up the loss.

\subsection{Branches and links}\label{sec:branches}

We use the forest argument of Chao, Huang and Liu~\cite{CHL}.
We give the details to specify the
choices of pairs and edges used below. Throughout this section
$k\geq 8$ is even and $H$ is an $n$-vertex system admissible for $k$.

Join two edges of $H$ whenever they share a pair, and call the components
of this graph \emph{branches}. Every connected set of $j$ edges spans
at most $j+2$ vertices, by adding edges in a connected order.
A branch of size at least $k$ would therefore have a connected
subset of $k$ edges on at most $k+2$ vertices. Thus every branch has
size less than $k$, and every connected set of edges is tight.
In a connected ordering of a branch $F$ with $b$ edges, each edge
after the first introduces one new vertex and meets an earlier edge in
a pair. This gives $2b+1$ shadow pairs in $F$. For each edge after the
first, choose one such earlier edge, selecting the resulting diamond
and its tip pair. Each selected tip pair consists of the new vertex and
a vertex outside the current edge. It cannot be covered by a later edge,
whose two old vertices form a previously covered pair. Thus there are
$b-1$ distinct selected tip pairs, all outside $P_1(F)$.

Form the bipartite incidence graph on the branches and the vertex pairs
of $H$, joining each branch to its shadow pairs and its selected tip
pairs. Write $Q$ for the set of pair vertices of positive degree and put
\[
 U=|Q\setminus P_1(H)|.
\]
A pair is a shadow pair of at most one branch.

\begin{lemma}\label{lem:branch-forest}
The incidence graph is a forest.
\end{lemma}
\begin{proof}
Suppose a cycle has successive branches $F_1,\ldots,F_t$ of sizes
$b_1,\ldots,b_t$, respectively. Write $p_i$ for the pair between
$F_{i-1}$ and $F_i$, with indices modulo $t$. Adding the branches in
order, each after the first meets the previous union in at least a pair,
and the last meets it in the two distinct pairs $p_t,p_1$. Thus the
union spans at most $1+\sum_i b_i$ vertices. By admissibility,
$\sum_i b_i\geq k$.

Take $b_1$ maximum. It is at least two since two branches cannot
share a shadow pair. If $b_1=2$, orient the cycle so that $p_2$ is a
shadow pair of $F_1$, as $F_1$ has only one selected tip pair.
In either case $F_1$ has a connected subset of $b_1-1$ edges spanning
$p_2$. Indeed, start with its supporting edge or selected diamond and
grow a connected set.
Let $j$ be minimal with $\sum_{i\leq j} b_i\geq k$ and put
$r=k-\sum_{i<j}b_i$. Here $j\geq 2$. If $r\geq 2$ or $p_j$ is a
shadow pair of $F_j$, take the first $j-1$ branches in full and a
connected $r$-edge subset of $F_j$ spanning $p_j$. Otherwise take
the specified $(b_1-1)$-edge subset of $F_1$, all the intermediate
branches and the selected diamond of $F_j$ with tip pair $p_j$.
In either case the sets chosen from different branches are
edge-disjoint and each after the first shares a pair with its
predecessor. We obtain $k$ edges on at most $k+2$ vertices, a
contradiction.
\end{proof}

At each pair vertex of positive degree, replace the incident star by
a star on the adjacent branches. Its centre is the branch covering
the pair if one exists, and an arbitrary adjacent branch otherwise.
This contracts one incidence edge at each pair vertex. By
Lemma~\ref{lem:branch-forest}, the resulting graph on branches is a
forest. We call its edges \emph{links}. In this section we count only links in
components with at least three branches. The definitions of the two
types below apply also to components with two branches.

Each link specifies a tight set of edges, its \emph{kernel}.
\begin{enumerate}
\item If a branch covers the linking pair $bc$, choose a covering edge
$abc$ once for this pair. The other branch has a selected diamond
$buv,cuv$ with tip pair $bc$. The kernel is
\[
 R=\{abc,buv,cuv\}.
\]
Its five vertices are distinct by admissibility. The only two pairs
outside its own shadow are $au,av$. If both are outside $P_1(H)$,
we call the link \emph{type A}. Otherwise call it \emph{type B} and,
after interchanging $u,v$ if necessary, choose an edge $auz$ covering
$au$. The initial piece for this type B link is $R\cup\{auz\}$.
Admissibility forces $z\notin V(R)$.
\item If no branch covers the linking pair $bc$, take the two
corresponding selected diamonds as the kernel
\[
 \{buv,cuv,bxy,cxy\}.
\]
Their six vertices are distinct by admissibility. This is a
\emph{type B} link with the kernel itself as its initial piece.
\end{enumerate}
Different links have distinct kernels. In the first case the only
diamond in the kernel determines its tip pair and the covering edge.
In the second case the two diamonds determine the link.
An initial piece $R\cup\{auz\}$ has only the original diamond, and
$abc$ is its only edge covering $bc$. In the second case neither
diamond has its tip pair covered. In particular, each initial piece
contains only its own kernel among the chosen kernels.

\begin{lemma}\label{lem:initial-reserve}
For every link in a component with at least three branches, we can
choose a tight set of edges, called a \emph{reserve}, in one of the
following two ways.
\begin{enumerate}
\item A single edge attached along a shadow pair of the kernel, with
one new vertex.
\item A diamond attached by its tip pair along a shadow pair of the
kernel or, for a kernel of two diamonds, along their common tip
pair, with two new vertices.
\end{enumerate}
The reserve is edge-disjoint from the initial piece (the kernel
itself for type A). All new vertices lie outside that piece. In particular a reserve for $R$
does not attach along $au$ or $av$.
\end{lemma}
\begin{proof}
If either of the two branches has an edge outside the kernel, choose
one adjacent to a kernel edge of that branch. It meets the kernel
in exactly two vertices by admissibility. Otherwise the two branches
are exhausted by the kernel. Since the component has at least three
branches, a third branch is linked to one of these two. For the kernel
$R$, the only selected tip pair in the two exhausted branches is $bc$,
covered by $abc$. For the kernel of two diamonds, both selected tip
pairs equal $bc$. Thus in either case the third branch supplies a
selected diamond whose tip pair is a shadow pair of the kernel or
the common tip pair in the second case. The other two vertices are
new by admissibility.

In the case of $R\cup\{auz\}$, the single reserve edge cannot be $auz$
since $au$ is outside the shadow of $R$. Each of the two edges of a
diamond reserve uses only one vertex of $R$, so again neither is $auz$.
If $z$ were a new vertex of the reserve, the union of the initial
piece and the reserve would have at most one more vertex than edges,
contrary to admissibility.
\end{proof}

Let $L_A,L_B$ count the links of the respective types. We have
\begin{equation}\label{eq:branch-count}
 3|Q|\geq 8e(H)+U-L_A-L_B.
\end{equation}
Indeed, consider a component of the forest on branches with $c$
branches, $m$ hyperedges and $u$ incident pairs outside $P_1(H)$.
Its branches have $3m$ incidences in the original forest. The
corresponding number of distinct incident pairs is therefore
$3m-c+1$. Counting the shadow pairs separately gives $2m+c+u$
for the same number, so $u=m-2c+1$. Thus
\[
 3(3m-c+1)-8m=u-c+2.
\]
This is at least $u$ when $c\leq 2$, and at least $u-(c-1)$ otherwise.
Summing over the components proves~\eqref{eq:branch-count}.

\subsection{Chains of tight sets}

Call a tight set $W$ an \emph{attachment} to a tight set $F$ along
a pair $q$ if $W\cap F=\varnothing$ and $V(W)\cap V(F)=q$. Thus
$W$ adds $|W|$ vertices. We say that a set spans a pair if its vertex
set contains the pair.

\begin{lemma}\label{lem:chain}
Let $F_1,\ldots,F_s$ be a nonempty sequence of tight sets, called pieces,
with $\sum_i |F_i|\le k$. For each $i$ designate a tight subset
$K_i\subseteq F_i$ of size three or four, called its kernel.
Suppose that $K_i\not\subseteq F_j$ for $i\ne j$.
Let $p_0,\ldots,p_s$ be vertex pairs such that
$p_{i-1},p_i\subseteq V(F_i)$ and $p_{i-1}\ne p_i$ for all $i$.
Suppose that every tight subset of $F_i$ whose vertex set contains
either $p_{i-1}$ or $p_i$ contains $K_i$ as an edge set.
Then the pieces are edge-disjoint, their union is tight, and
\[
 V(F_i)\cap V(F_1\cup\cdots\cup F_{i-1})=p_{i-1}
 \qquad (2\le i\le s).
\]
Every tight subset of their union meeting at least two pieces in edges contains the kernels
of at least two pieces. Moreover, $\sum_i|F_i|<k$ and $p_s\ne p_0$.

We may also prescribe attachments to each $F_i$. Those at the same
piece must be pairwise edge-disjoint.
Each attachment at $F_i$ must have fewer than $\min_j|K_j|$ edges
and attach along a pair different from $p_{i-1},p_i$. If the sum
of the sizes of the pieces and all prescribed attachments is at
most $k$, the same conclusions hold for the enlarged pieces, with
the same kernels. No disjointness between attachments at different
pieces is assumed.
\end{lemma}

\begin{proof}
Write $T_i=F_1\cup\cdots\cup F_i$. First ignore the attachments.
We argue by induction, also maintaining that any tight subset of $T_i$ whose vertex set contains
$p_i$ contains $K_i$. All assertions hold for $i=1$.

Suppose $i\ge 2$. If $F_i$ shares an edge with $T_{i-1}$, the intersection
is tight and its vertex set contains $p_{i-1}$, by Lemma~\ref{lem:tight}\ref{it:common}.
It follows that $K_i\subseteq T_{i-1}$. This kernel cannot lie in a single
earlier piece by hypothesis. If it meets more than one earlier piece,
it contains at least two earlier kernels by induction. These are
edge-disjoint and have at least six edges together, whereas $|K_i|\le4$.
This rules out any common edge. Since both vertex sets contain $p_{i-1}$,
their intersection is exactly $p_{i-1}$ and $T_i$ is tight.

If a tight subset $S$ of $T_i$ uses edges on both sides of this last
attachment, its two restrictions are tight and each contains $p_{i-1}$
in its vertex set. Indeed, the two vertex sets overlap in at most two
vertices and each restriction spans at least two more vertices than
edges. Equality for $S$ forces equality in both bounds. Thus $S$ contains
$K_i$ and $K_{i-1}$ by the hypothesis on $F_i$ and the induction
hypothesis on $T_{i-1}$. This proves the assertion about subsets meeting
more than one piece. Since $p_i\ne p_{i-1}$, a tight subset of $T_i$
containing $p_i$ in its vertex set must use an edge of $F_i$. It therefore
contains $K_i$ whether it lies entirely in $F_i$ or meets both sides.
This completes the induction. Finally, $T_s$ is tight, so it has fewer
than $k$ edges. For $s\ge2$, the pair $p_s$ is not contained in
$V(T_{s-1})$, which contains $p_0$.

Now add the attachments in rounds, at most one per piece in
each round. Write $J_i$ for the current pieces and suppose that the
conclusions hold for them. An attachment $W$ at $F_i$ is
edge-disjoint from $J_i$ and meets $V(J_i)$ in at least its
attaching pair. By Lemma~\ref{lem:tight}\ref{it:join} the intersection is
exactly that pair and $J_i\cup W$ is tight. A tight subset of $J_i\cup W$ spanning
$p_{i-1}$ or $p_i$ must use an edge of $J_i$, since $W$ alone spans
neither pair. By Lemma~\ref{lem:tight}\ref{it:common}
its intersection with $J_i$ is tight and spans the same pair, so
contains $K_i$. Moreover, for $j\ne i$ the kernel $K_j$ is disjoint
from $J_i$ and too large to lie in $W$. We can therefore apply the
first part of the lemma to the pieces enlarged in this round.
This proves the assertion by induction.
\end{proof}

\subsection{Two forests on pairs}

For each counted link of type A put an edge between the pairs $au$ and $av$
of its kernel $R=\{abc,buv,cuv\}$ in a multigraph on the pairs outside
$P_1(H)$. Both pairs are outside the shadow by definition. In $R$,
neither has a tight witness smaller than $R$ itself. Indeed, the only
tight two-edge subset is the diamond $\{buv,cuv\}$, which omits $a$.

\begin{lemma}
The multigraph of type A is a forest.\label{lem:a-forest} In particular,
\[
 L_A\leq \binom{n}{2}-|P_1(H)|.
\]
\end{lemma}
\begin{proof}
Suppose that it contains a cycle, allowing a cycle of length two.
By Lemma~\ref{lem:chain} applied with the pieces equal to their kernels,
the cycle has more than $k/3$ edges. At each kernel fix a reserve
from Lemma~\ref{lem:initial-reserve}. It has size one or two and
attaches along a shadow pair, so Lemma~\ref{lem:chain} applies to
any segment with any of its reserves whenever the total size is
at most $k$. We reach $k$ as follows.

If $3\mid k$, taking $k/3$ successive kernels already contradicts
Lemma~\ref{lem:chain}. If $k\equiv 2\pmod 3$, take
$s=(k-2)/3$ successive kernels.
A reserve of size two or two reserves of size one suffice, and $s\geq2$.
If $k\equiv 1\pmod 3$ and some reserve has size one, take a segment of
$s=(k-1)/3$ kernels containing its kernel and use this reserve.
Otherwise choose $s=(k-4)/3\geq 2$ and use two reserves of size two.
Every case gives a contradiction.
\end{proof}

For type B we enlarge the initial piece until it gives two pairs
outside $P_{\le 2}(H)$. We keep some attachments in reserve so that
we can again reach exactly $k$ edges. Here each attachment is a single
edge or a diamond attached by its tip pair.

\begin{lemma}\label{lem:grow-b}
For each counted link of type B with kernel $K$, there is a tight piece $F$
of size $\ell$ with $4\leq\ell\leq k/2$, two distinct marked pairs
$p,p'\subseteq V(F)$ outside $P_{\leq 2}(H)$, and a family
$\mathcal W$ of reserve attachments to $F$, with the following properties.
\begin{enumerate}
\item Among the kernels of the chosen links, $F$ contains only $K$.
Every tight subset of $F$ whose vertex set contains $p$ or $p'$
contains $K$.
\item\label{it:reserve} The attachments in $\mathcal W$ have mutually disjoint sets
of new vertices, and have pairwise disjoint edge sets disjoint from $F$.
Putting $b=\sum_{W\in\mathcal W}|W|$, we have
\[
 \ell+b<k,\qquad b\geq 1,\qquad b\geq \ell-2\quad\text{if }\ell\geq5.
\]
If all reserve attachments have size two, then $\ell$ is even.
\end{enumerate}
\end{lemma}

\begin{proof}
We keep the size bounds and the disjointness conditions in
part~\ref{it:reserve},
and require that $F$ contain only its own kernel $K$. We also keep
at least four distinct candidate pairs in $V(F)$. Each tight
subset of $F$ spanning a candidate must contain $K$, and no reserve
may attach along a candidate. Put
$J=F\cup\bigcup_{W\in\mathcal W}W$. It is tight. As in the last
paragraph of the proof of Lemma~\ref{lem:chain}, every tight subset
of $J$ spanning a candidate still contains $K$.

Start with the four-edge initial piece and the reserve from
Lemma~\ref{lem:initial-reserve}. For $F=\{buv,cuv,bxy,cxy\}$
take $ux,uy,vx,vy$. A tight subset spanning such a pair must use
both diamonds in full. Indeed, a single edge from one diamond introduces
two vertices outside the other, while adding just one edge. In the other
case, $F=\{abc,buv,cuv,auz\}$, take
\[
 av,\quad zb,\quad zc,\quad zv.
\]
In $R=\{abc,buv,cuv\}$ the only tight subset spanning $au$ or $av$
is $R$ itself. A tight subset of $F$ using $auz$ and at least one
other edge must include a tight subset of $R$ spanning $au$, since
$z$ is new. This also handles $av$ if the subset uses $auz$.
The initial reserve attaches along none of the four candidates
and gives $b\ge1$, $\ell+b\le6<k$.

Suppose now there are fewer than two candidates outside
$P_{\leq 2}(H)$. Choose three distinct candidates $q_1,q_2,q_3$ in
$P_{\leq 2}(H)$. For each choose a single edge covering it if possible,
and otherwise a diamond with that tip pair. This is possible since a
tight two-edge witness is a diamond and the only pair outside its
shadow is its tip pair. Denote the three choices by $D_i$ and their
sizes by $d_i$, ordering them so that $d_2\leq d_1\leq d_3$.

Each $D_i$ is disjoint from $J$. Otherwise
$|D_i\cup J|\le|J|+1\le k$, so by Lemma~\ref{lem:tight}\ref{it:common}
the intersection $D_i\cap J$ would be tight, span $q_i$ and hence
contain $K$, although $d_i\le2$. The three $D_i$ are pairwise
edge-disjoint by Lemma~\ref{lem:tight}\ref{it:outside}, applied to $F$ with
$\ell+d_i+d_j\le k/2+4\le k$.

In fact,
\[
 \ell+b+d_1+d_2+d_3<k.
\]
Otherwise we could take $F$ and select precisely $k-\ell$ further
edges by taking whole attachments from $\mathcal W$ and the three
new choices. To see this, a list of ones and twos containing the entry $1$
realizes every sum from zero to its total. If all entries are
twos, $\ell$ is even, so the required sum is even. The resulting set
spans at most $k+2$ vertices, a contradiction. Since the full union
has fewer than $k$ edges, it is tight by admissibility and all the
new vertices from different attachments are distinct.

Replace $F$ by $F'=F\cup D_1$ and add $D_2,D_3$ to the reserve family.
Let $\ell'=\ell+d_1$ and $b'=b+d_2+d_3$. We have
$b'\geq \ell'-2$. For $\ell=4$ this follows from
$1+d_2+d_3\geq 2+d_1$, and for $\ell\geq 5$ it follows from
$b\geq\ell-2$. If the new reserve consists only of diamonds,
then the old one did too and $d_2=d_3=2$. Hence $d_1=2$ and
$\ell'$ is even. Since $2\ell'-2\le\ell'+b'<k$ and $k$ is even,
we also have $\ell'\leq k/2$.

No new kernel occurs in $F'$. Indeed $q_1$ has no witness of size
one or two in $F$. Hence a single new edge neither forms a diamond
with an old edge nor covers an old tip pair. If $D_1$ is a diamond,
each new edge has just one old vertex, and the new tip pair is
neither covered by an old edge nor a tip pair of an old diamond.

Take as candidates all $d_1\ell\ge4$ pairs joining a new vertex of
$D_1$ to a vertex of $V(F)\setminus q_1$. A tight subset spanning
such a pair uses edges on both sides of the join of $D_1$ and $F$.
As in Lemma~\ref{lem:chain}, its part in $F$ is tight and spans
$q_1$, so it contains $K$. All reserve attachments meet $V(F')$
only in old vertices, as required. Each step increases $\ell$,
which stays at most $k/2$. Thus the process ends with two candidates
outside $P_{\le 2}(H)$. Mark them.
\end{proof}

For each counted link of type B put an edge between the two marked pairs
from Lemma~\ref{lem:grow-b}, on the vertex set of all pairs outside
$P_{\leq 2}(H)$.

\begin{lemma}\label{lem:b-forest}
The multigraph of type B is a forest. In particular,
\[
 L_B\leq \binom{n}{2}-|P_{\leq 2}(H)|.
\]
\end{lemma}
\begin{proof}
Suppose there is a cycle, possibly of length two. Apply
Lemma~\ref{lem:chain} to the pieces of the cycle. Their sizes must
sum to more than $k$. Starting with a piece of maximum size $L$,
take a longest initial segment with sum of sizes $m\leq k$ in
one direction around the cycle. Since $L\leq k/2$, the segment has
at least two pieces. By Lemma~\ref{lem:chain}, these pieces
$F_1,\ldots,F_s$ form a tight union with $m<k$ edges. The deficit
$r=k-m$ satisfies $1\leq r\leq L-1$ by maximality.

We can select whole reserve attachments from the families of
these pieces with total size $r$, initially counting the attachments
with their labels. For $L\geq 5$, there are at least $L-2$ reserve edges
for the first piece and at least one for the second. For $L=4$ all
pieces have size four, so $r$ is even and at most two, and again
there are enough edges. If all reserve attachments have size two
then all pieces have even size, so $r$ is even. Otherwise all sums
up to the total size are attainable.

Each chosen attachment has size at most two, less than any kernel
size. Its attaching pair is in $P_{\le 2}(H)$, so differs from both
marked pairs. Lemma~\ref{lem:chain} now gives a contradiction, since
the total size including the selected attachments is exactly $k$.
\end{proof}

\begin{proof}[Proof of Theorem~\ref{thm:upper}]
Put $P=P_{\le k/2}(H)$. The pairs used as vertices incident with
an edge of either multigraph lie in $P$. A type A pair has a
three-edge witness and a type B pair has a witness of size
$\ell\le k/2$. We may therefore discard all vertices outside $P$ in
Lemmas~\ref{lem:a-forest} and~\ref{lem:b-forest}, giving
\[
 L_A\le |P|-|P_1(H)|,\qquad L_B\le |P|-|P_{\le 2}(H)|.
\]
Since $P_1(H)\subseteq Q\subseteq P_{\le 2}(H)$ and
$U=|Q|-|P_1(H)|$, inequality~\eqref{eq:branch-count} implies
\begin{align*}
 8e(H)&\le 3|Q|-U+L_A+L_B\\
      &\le 2|Q|+2|P|-|P_{\le 2}(H)|\\
      &\le 2|P|+|P_{\le 2}(H)|.
\end{align*}
This is the claimed inequality. On $n$ vertices it gives
$e(H)\le (3/8)\binom{n}{2}$. Theorem~\ref{dp} gives the upper
bound on $\pi(k)$.
\end{proof}

\section{Multiples of six}

We retain the branches, links and kernels of Section~\ref{sec:branches}.
In the absence of tight six-sets, two edge-disjoint three-edge
witnesses cannot span the same pair. For links with four-edge pieces
we shall need a little more information.

\begin{theorem}\label{thm:sixfree}
Suppose $k\ge 12$ is divisible by six. If $H$ is admissible for $k$
and has no tight set of six edges, then
\[
 11e(H)\le 4|P_{\le 2}(H)|+
       |P_{\le 3}(H)\setminus P_{\le 2}(H)|
       +|P_{\le 4}(H)\setminus P_{\le 2}(H)|.
\]
More precisely, the final term may be replaced by $|M|$, where
$M\subseteq P_4(H)\setminus P_{\le 2}(H)$ and each $p\in M$ has
nested tight witnesses $F\subset G$ with $|F|=4$ and
$|G|\in\{5,7\}$.
\end{theorem}

\begin{proof}
In this proof use \emph{all} links of the branch forest,
including a link in a component of two branches. As before, $Q$
is the set of all shadow and selected tip pairs and
$U=|Q\setminus P_1(H)|$. The calculation preceding
\eqref{eq:branch-count} gives, for a component with $c$ branches,
$m$ edges and $u$ pairs of $Q$ outside the shadow,
\begin{equation}\label{eq:six-local}
 4(3m-c+1)-11m=u-2c+3.
\end{equation}
Thus it suffices to count $2c-3$ extra units for each component with
$c\ge2$. Each link will yield two units, except that for the unique
link of a component with $c=2$ we need only one. We describe the
sets of pairs furnishing the units, keeping track of their possible
intersections.

For every kernel $R=\{abc,buv,cuv\}$ record those of $au,av$ that
are outside $P_1(H)$. No pair is recorded twice. In fact,
if two distinct such kernels span the same recorded pair and share
an edge, their intersection is tight and spans this pair by
Lemma~\ref{lem:tight}\ref{it:common}. In each kernel the
only tight subset spanning a recorded pair is the kernel itself.
The kernels would therefore be equal. If the kernels are edge-disjoint,
their union would be a tight set of six edges. Write $Z$ for the
set of recorded pairs.

A link with two recorded pairs needs no further work. The same is
true for a link with one recorded pair if $c=2$. Each remaining
link with a three-edge kernel has a covering edge $auz$ as in
Section~\ref{sec:branches}, after relabelling. Take
$F=R\cup\{auz\}$, and mark the three pairs $zb,zc,zv$.
If $c\ge3$, Lemma~\ref{lem:initial-reserve} gives a reserve.
It must be a single edge, since a diamond reserve would make a
tight set of six edges. If $c=2$, both $au$ and $av$ are covered,
and we take an edge covering $av$ as the reserve. This edge is outside
$F$ and adds exactly one new vertex by admissibility. In either case
$F$ has a single reserve edge which does not cover a marked pair.

Next consider a link with an uncovered common tip pair. Write
$F=\{buv,cuv,bxy,cxy\}$ for its kernel and consider the four pairs
$ux,uy,vx,vy$.
If $c\ge3$, or if one of the two branches has more than two edges,
there is a single reserve edge attached along a shadow pair of $F$.
Indeed, when a branch has an extra edge, use one adjacent to the
kernel. In the remaining case with $c\ge3$ the initial reserve
lemma would give a diamond and hence a forbidden tight six-set.
Mark any three of the four pairs.

We are left with components consisting of just two diamonds with
common tip pair $bc$. If $bc\notin Z$, use $bc$ itself for the one
unit needed in \eqref{eq:six-local}. Write $Z_0$ for the set of
pairs used this way. They are distinct since each pair vertex of
the incidence forest belongs to a unique component. If $bc\in Z$
and one of the four pairs $ux,uy,vx,vy$ is covered, use an edge
covering that pair as the single reserve edge. Mark the three remaining
pairs. Finally, if $bc\in Z$ and none of the four pairs is covered,
take as reserve the three-edge kernel recording $bc$ and mark any
three of the four pairs. This reserve is edge-disjoint from $F$,
since the two diamonds constitute a whole component of the branch
forest and the kernel recording $bc$ lies in another component.
It meets $V(F)$ exactly in $bc$ by admissibility.

Let $\mathcal F$ be the family of four-edge sets $F$ just marked.
Each $F$ has a reserve $W_F$ of size $d_F\in\{1,3\}$ such that
$F\cup W_F$ is tight. In each case $V(W_F)\cap V(F)$ is a pair
different from each of the three marked pairs. We check that every
marked pair $q$ lies outside $P_{\le2}(H)$.
Inside $F$, any tight subset spanning $q$ must be all of $F$.
Indeed, the argument for the initial candidates in
Lemma~\ref{lem:grow-b} gives this for two diamonds. In the other
case each mark requires the edge $auz$ and a tight subset of $R$
spanning $au$, hence all of $R$.
When $d_F=3$ the marks are uncovered by construction. When $d_F=1$,
an edge covering a mark would be outside $F\cup W_F$ and would
give a tight six-set with it. If a diamond witnesses a mark, it is
edge-disjoint from $F$, since otherwise its intersection with $F$
would be tight and span that mark. Thus it too would give a tight
six-set with $F$.

Write $M$ for the set of all marked pairs. Each has the stated
nested witnesses $F$ and $F\cup W_F$. Form a bipartite incidence graph
on $\mathcal F$ and $M$, with three incidences per member of $\mathcal F$.
The pieces are distinct since each contains only its own original
kernel. On a cycle take $K_i=F_i$ in Lemma~\ref{lem:chain}. The
cycle has more than $k/4$ pieces, and any $k/4$ consecutive pieces
give a contradiction if $4\mid k$. Otherwise $k\equiv6\pmod{12}$
and $k\ge18$. Among the first three pieces, two have reserves of
the same size $d\in\{1,3\}$. Take the first $(k-2d)/4\ge3$ pieces
and these two reserves. Each reserve attaches away from the marks
and has size less than four. The last assertion of
Lemma~\ref{lem:chain} excludes this choice of total size $k$.
Thus the graph is a forest and $3|\mathcal F|\le|\mathcal F|+|M|$.

The disjoint sets $Z$ and $Z_0$ are contained in
$P_{\le3}(H)\setminus P_1(H)$. In each component with $c\ge3$
we have counted two units per link from the recorded pairs or
from the four-edge sets. For $c=2$ we have at least one unit.
Since $|Q\setminus P_1(H)|=U$, summing \eqref{eq:six-local} gives
\begin{align*}
 11e(H)
 &\le 4|Q|-U+|Z|+|Z_0|+2|\mathcal F|\\
 &\le 4|Q|+|P_{\le3}(H)\setminus Q|
            +|M|.
\end{align*}
Here $M$ may meet $Z$. A pair in the intersection is allowed a
unit in each of the two last terms of the theorem. Enlarging $Q$
to $P_{\le2}(H)$ proves the result.
\end{proof}

\begin{theorem}\label{thm:sixmultiples}
For every integer $m\ge2$, we have $\pi(6m)\le2/11$.
\end{theorem}

To prove Theorem~\ref{thm:sixmultiples} we shall remove certain
tight sets and count the pairs gained when we put them back.
The next lemma will also be used in Section~\ref{sec:packet-transfer}.

\subsection{Choosing tight sets of several sizes}\label{sec:choose}

Let $d,m\ge2$ be integers, $K=dm$ and $H$ admissible for $K$. Put
$h(a)=\lceil a/2\rceil$. At each step choose a family of tight sets
among the remaining edges, with $1\le a<m$ as large as possible.
In all choices $|B_j|=dj$. The ordinary choice is
\[
 B_{h(a)}\subset\cdots\subset B_a,\qquad X=V(B_{h(a)}).
\]
We allow two variations, each only where indicated.
\begin{enumerate}
\item For the proof of Theorem~\ref{thm:sixmultiples}, when $d=6$
and $a\ge7$, we also allow
\[
 B_4\subseteq B_5\cap B_6,\qquad
 B_5\cup B_6\subseteq B_7\subset\cdots\subset B_a.
\]
Take $X=V(B_4)$ if $h(a)\le6$ and $X=V(B_{h(a)})$ otherwise.
We do not require $B_5\subseteq B_6$.
\item For $d=12$ we also allow $B_{3/2}\subset B_2$ at $a=2$,
with $X=V(B_{3/2})$. These sets have 18 and 24 edges.
At a tie at $a=2$ prefer this choice.
\end{enumerate}

Delete $B_a$ and repeat until no choice remains. The final system
$G$ has no tight $d$-set, by the option $a=1$. Index the steps by
$i=1,\ldots,s$. Write $a_i,B^i_j,X_i$ for the choices at step $i$,
$U_i=V(B^i_{a_i})$ and $H_i$ for the system just after that step.
Put $A_i=\binom{X_i}{2}$ and
\[
 C_i=A_i\cup D_i,\qquad
 D_i=\begin{cases}
 P_1(B^i_2\setminus B^i_1)\setminus A_i
          &\text{for an ordinary choice at } a_i=2,\\
 \varnothing&\text{otherwise}.
 \end{cases}
\]
Each $C_i$ lies in $\binom{U_i}{2}\cap P_{\le K/2}(H)$. Indeed,
$2h(a_i)\le a_i+1\le m$, and the 18-edge choice requires $m\ge3$.

\begin{lemma}\label{lem:restore}
Every $d$ edges of $H_i$ use more than $d$ vertices outside $U_i$.
For an ordinary choice at $a_i=2$, we have $|D_i|\ge2d$.

Let $w$ be any pair weights in $[0,1]$. Put $v_i(p)=1$ if
$p\in P_1(H_i)$ and $v_i(p)=w(p)$ otherwise. Raising the weights
to one on $\bigcup_i C_i$ increases their sum by at least
\[
 \mathbf 1_{\{s>0\}}+\sum_{i=1}^s\left(\sum_{p\in C_i}(1-v_i(p))-1\right).
\]
\end{lemma}
\begin{proof}
The values $a_i$ are nonincreasing. If $d$ edges of $H_i$ use at
most $d$ vertices outside $U_i$, adjoining them to $B^i_{a_i}$
gives a forbidden set if $a_i+1=m$, and a tight set otherwise.
In the latter case append it to the chosen family, dropping initial
terms if necessary in an ordinary choice. The first variation
still has the prescribed inclusions. In the second, the last two
sets have sizes 24 and 36, an ordinary choice at $a=3$. This
contradicts maximality.

To count the repetitions among the $A_i$, join $i$ to $j$ if
$|X_i\cap X_j|\ge2$. We claim that in every
component the $a_i$ sum to less than $m$. Start with an index of
maximum value $M$ in the component and repeatedly take an index
adjacent to one already chosen. Suppose the shortest prefix $I$
reaching a sum of at least $m$ ends with value $b$. It has at least
two terms. Put $h_i=h(a_i)$ except that $h_i=3/2$ in the second
variation. As $h_i\le(a_i+1)/2$ and $b\le M$, the first and last
lower endpoints sum to at most $M+1$. Thus
\[
 \sum_{i\in I}h_i\le 1+\sum_{i\in I}a_i-b\le m.
\]
For ordinary choices and the first variation, every integer $j$
from $h_i$ to $a_i$ is available with $X_i\subseteq V(B^i_j)$.
Pair off the choices with $h_i=3/2$. Each pair gives either
$3/2+3/2=3$ or $2+2=4$. Use 2 for any unpaired choice.
We can therefore realize every integer from
$\lceil\sum_{i\in I}h_i\rceil$ to $\sum_{i\in I}a_i$, in particular
$m$. The corresponding sets are edge-disjoint, and each after the
first meets the preceding vertex union in at least two vertices.
This gives $K$ edges on at most $K+2$ vertices.

Now in the same order use the tight set with vertex set $X_i$
specified at each step. The union within a component has fewer than
$K$ edges. Thus each set after the first meets the preceding union
in exactly two vertices. This costs at most one pair. Distinct
components share no pair, so $\sum_i|A_i|-|\bigcup_i A_i|\le s-1$
if $s>0$.

For an ordinary choice at $a_i=2$, split $B^i_2\setminus B^i_1$
into components under adjacency along a pair. A component of $t$
edges has $t+2$ vertices and $2t+1$ shadow pairs, by a connected
ordering. It meets $X_i$ in at most two vertices since $d+t<K$.
Thus it gives at least $2t$ pairs in $D_i$. The shadows of the
components are disjoint, giving $|D_i|\ge2d$. For $j>i$ we have
$a_j\le2$ and the second variation cannot occur, as it would have
been preferred at step $i$. Thus $X_j$ is the vertex set of $d$
edges of $H_i$. By the first assertion $|X_j\cap U_i|\le1$,
so $D_i\cap A_j=\varnothing$.

Finally $1-v_i(p)=0$ on every later $D_j$, since $D_j\subseteq
P_1(H_i)$. Hence pairs counted more than once with positive gain
can repeat only among the $A_i$. The bound follows.
\end{proof}

\subsection{Restoring the tight six-sets}\label{sec:restore-six}

We shall use the following observation here and in
Section~\ref{sec:packet-transfer}. For $d=6$ or $12$, any list
of $d$ positive proper divisors of $d$ has a sublist summing to $d$.

Indeed, suppose that no such sublist exists. For $d=6$ there
are at most two twos and one three. Thus at least three entries
are ones. For $d=12$, a six can occur only once. If it occurs,
there are at most two fours and, by the case $d=6$, at most five
entries from $\{1,2,3\}$, too few in all. Without a six there
are at most five twos, three threes and two fours. Hence there
are at least two ones and the third smallest entry is at most
three. In both cases left to consider, the entries in increasing
order start at one and each is at most one plus the sum of its
predecessors. By induction their subsums fill the interval from
zero to the total, a contradiction.

\begin{proof}[Proof of Theorem~\ref{thm:sixmultiples}]
Put $k=6m$ and let $H$ be admissible for $k$. We shall show that
$11e(H)\le4|P_{\le k/2}(H)|$.
If $G\subseteq H$ has no tight six-set, Theorem~\ref{thm:sixfree}
gives pair weights
\[
 w(p)=\mathbf{1}_{P_{\le 2}(G)}(p)
       +\tfrac14\mathbf{1}_{P_{\le 3}(G)\setminus P_{\le 2}(G)}(p)
       +\tfrac14\mathbf{1}_{M}(p),
 \qquad \sum_p w(p)\ge \tfrac{11}{4}e(G).
\]
Here $M\subseteq P_4(G)\setminus P_{\le 2}(G)$, and each pair in
$M$ has tight witnesses $F\subset F'$ of sizes four and either five
or seven. In particular $0\le w(p)\le1$.

Suppose first that $m=3$. Remove a maximal family of edge-disjoint
tight six-sets, leaving $G$.
Their vertex sets have size eight, any two meet in at most two vertices,
and no one of them meets two others in pairs, since this would give
eighteen edges on at most twenty vertices. Thus the total number of
repeated pairs is at most half the number of removed sets.

For each removed set with vertex set $U$, at most eleven pairs of $U$
belong to $P_{\le 4}(G)$. Indeed, choose one witness of size at most
four for each such pair. By Lemma~\ref{lem:tight}\ref{it:outside}, as $6+4+4\le18$, these witnesses are
edge-disjoint, so their sizes have no subcollection with sum twelve.
The observation with $d=12$ now applies.

Raising the weights to one on the pairs of every removed set gains
on average at least $28-11-1/2=33/2$ per set. Together with the
weights on $G$, all of which are supported on $P_{\le 4}(G)$,
this gives $4|P_{\le 6}(H)|\ge11e(H)$.

Now suppose that $m\ne3$. Apply the procedure of
Section~\ref{sec:choose} with $d=6$, allowing the first variation.
We first prove
\begin{equation}\label{eq:sixfourmarks}
 |M\cap\tbinom{U_i}{2}|\le10 \qquad (a_i=2).
\end{equation}
Here $a_i=2<m$ and $m\ne3$, so $m\ge4$. If there are eleven such pairs, choose
six with the same larger witness size $r\in\{5,7\}$.
Write their witnesses in $G$ as $F_j\subset F'_j$,
where $|F_j|=4$ and $|F'_j|=r$ for $1\le j\le 6$.
When $m=4$, three four-edge witnesses are edge-disjoint by
Lemma~\ref{lem:tight}\ref{it:outside}, since $4+4\le k-12$.
They give the forbidden $k$ edges together with $B^i_2$.
When $m\ge5$, even the six larger witnesses are pairwise
edge-disjoint, since $2r\le14\le k-12$.

Start each of the following four sets with $B^i_2$. The entries
in the table specify the sizes of the extra witnesses taken in order
from the six chosen pairs, using $F_j$ for size four and $F'_j$
for size $r$. Trailing witnesses are omitted.
\[
\begin{array}{c|c|c|c}
 &\text{extra edges}&r=5&r=7\\ \hline
 B'_4 &12&4,4,4&4,4,4\\
 B'_5 &18&5,5,4,4&7,7,4\\
 B'_6 &24&5,5,5,5,4&4,4,4,4,4,4\\
 B'_7 &30&5,5,5,5,5,5&7,7,4,4,4,4
\end{array}
\]
Each added witness meets $U_i$ in a pair, so $B'_j$ has $6j$ edges
on at most $6j+2$ vertices. If $5\le m\le7$, row $m$ gives a
contradiction. If $m\ge8$, all four sets are tight. The inclusions
$F_j\subset F'_j$ ensure
$B'_4\subseteq B'_5\cap B'_6$ and $B'_5\cup B'_6\subseteq B'_7$.
This gives a family of the first variation with $a=7$ available at
step $i$, contradicting $a_i=2$. This proves \eqref{eq:sixfourmarks}.

With $v_i$ as in Lemma~\ref{lem:restore}, we show that
\begin{equation}\label{eq:sixgain}
 |C_i|-\sum_{p\in C_i} v_i(p)-1\ge\frac{33}{2}a_i.
\end{equation}
If $C_i\cap M=\varnothing$, choose a witness in $H_i$ of size one,
two or three for each pair with $v_i(p)>0$. They are edge-disjoint
by Lemma~\ref{lem:tight}\ref{it:outside}, as $k-|B^i_{a_i}|\ge6$. Their sizes
have no subsum six by Lemma~\ref{lem:restore}. Thus there are at most
five such pairs by the observation with $d=6$.

Otherwise take a four-edge witness in $G$ for $p\in C_i\cap M$.
The same argument with $4+2$ rules out a two-edge witness in $G$
on any other pair of $C_i$, and $p\notin P_{\le2}(G)$. With
$4+1+1$ we see that at most one pair of $C_i$ lies in $P_1(H_i)$.
This holds even if one of the two edges covers $p$, since then it
lies outside $G$ and hence outside the four-edge witness. Finally
$3+3$ allows at most one pair in $P_3(G)$. Thus
\[
  \sum_{p\in C_i}v_i(p)\le \frac54+\frac14|C_i\cap M|.
\]
For $a_i=2$, \eqref{eq:sixfourmarks} now gives a bound of five
in both cases, so the left side of \eqref{eq:sixgain} is at least
$28+12-5-1=34$.
For $a_i\ne2$, since $|C_i|\ge28$, the bound
$5/4+|C_i|/4$ holds in both cases. It suffices that
\[
 \frac34|C_i|-\frac94\ge\frac{33}2 a_i .
\]
For $a_i=1$ the left side is $75/4$.
When $X_i$ comes from $B^i_{h(a_i)}$ with $h=h(a_i)\ge2$,
we have $a_i\le2h$, and the excess over $33h$ is $\tfrac34(h-2)(18h+1)$. In the remaining case
$|X_i|=26$ and $a_i\le12$, giving the same required estimate
since $3\cdot325/4-9/4>198$.

By Lemma~\ref{lem:restore} and \eqref{eq:sixgain} the resulting
total weight is at least
\[
 \tfrac{11}{4}e(G)+\tfrac{33}{2}\sum_i a_i=\tfrac{11}{4}e(H).
\]
All pairs used belong to $P_{\le k/2}(H)$, as required.
Now $11e(H)\le4|P_{\le k/2}(H)|\le4\binom{|V(H)|}{2}$ in both cases.
Theorem~\ref{dp} gives the result.
\end{proof}

\section{The case \texorpdfstring{$k=12$}{k=12}}

\begin{theorem}\label{thm:twelve-upper}
Every system $G$ admissible for twelve satisfies
\[
 92 e(G)\le 31\binom{|V(G)|}{2}.
\]
More precisely, there are weights $w_G(p)\in[0,1]$ supported on
$P_{\le6}(G)$ of total weight at least $92e(G)/31$. If
$p\notin\bigcup_{j\in\{1,2,3,4,6\}}P_j(G)$, then $w_G(p)\le 2/31$.
\end{theorem}

We remove tight six-sets and then tight four-sets. We construct
weights on the remaining system and extend them as we put the
deleted sets back.

\subsection{Systems without tight four- or six-sets}\label{sec:clean12}

Let $L$ be admissible for twelve and contain no tight four- or six-set.
Two edge-disjoint witnesses for the same pair cannot have sizes
summing to $4$, $6$ or $12$, by Lemma~\ref{lem:tight}\ref{it:join}. We first
describe the pairs responsible for a loss in the count of
Section~\ref{sec:upper}.

As before, join two edges if they share a pair. The components have
at most three edges, since four connected edges would be tight.
A three-edge component $T$ has seven shadow pairs on five vertices.
Of the three remaining pairs at least two are tips of diamonds in
$T$, by the connected ordering in Section~\ref{sec:branches}.
If there is a pair left over, call it the \emph{mark of $T$}.
Thus $T$ has either three tips or two tips and one mark. None of
these three pairs is in $P_1(L)$, by $3+1=4$.

In what follows a \emph{diamond component} has exactly two edges.
No two such components have the same tip pair, by $2+2=4$.
If the tip pair of a diamond component is covered by an edge $e$,
then $\{e\}$ is a component. Otherwise $e$ and a neighbour would
give a two-edge witness disjoint from the diamond, contrary to
$2+2=4$. In particular $e$ is unique. We call the diamond
\emph{primary at $\{e\}$}.

Fix a one-edge component $S=\{abc\}$, also called a root. There
are $d\le3$ primaries at $S$. If $D=\{buv,cuv\}$ is one of them,
then $S\cup D$ is tight. The only pairs on its five vertices outside
its shadow are $au,av$. We call these the \emph{gaps of $D$}.
Neither belongs to $P_1(L)$, by $3+1=4$. If a gap is the tip pair
of a diamond component, we call that diamond \emph{secondary to $D$}.

All gaps are distinct. For two primaries at the same root this
follows by joining both to $S$, which gives a tight five-set.
At different roots it follows from $3+3=6$. The latter sum also
shows that no gap is a pair of vertices of a three-edge component.
Consequently the secondary diamonds are distinct and none is primary.

Group each root with its primaries and their secondaries.
There are $h\le2d$ secondaries in the group. Leave each remaining
diamond component and each three-edge component in a group by itself.
This partitions the edges. In a rooted group any choice of at most
five diamonds, including the primary of every chosen secondary,
forms a tight set with $S$. Add the primaries first. Each diamond
uses two old vertices and adds at most two new ones, so it adds
exactly two by admissibility. In particular the common pairs of
all diamonds in a group are pairwise disjoint and avoid $V(S)$.
For any two of them we need only the chosen diamonds and their
primaries, at most four diamonds.

Call a group with $d=1$ and $h=0$ a \emph{simple group}. Its two
gaps have a common three-edge witness. In every other rooted group,
a gap not used by a secondary has witnesses of sizes three and five,
one containing the other. Indeed, add another primary, or the
secondary on the other gap. Call such a gap \emph{extendible}.

Conversely, any tight five-set containing $S\cup D$ arises in
one of these two ways. Its two other edges meet $V(S\cup D)$
in at most one vertex each, by $3+1=4$. Both must therefore
contain the two new vertices. They form a diamond component,
since another neighbour would give a tight six-set. Its tip
pair lies in $V(S\cup D)$ but not in $V(D)$, by $2+2=4$.
Thus it is a root pair or a gap of $D$.

For $d+h\ge3$ we use the following additional pairs, called
\emph{long pairs}.
\begin{itemize}
\item For a secondary $D'$ of $D$, join either vertex of the common
pair of $D'$ to any of the three vertices of $S\cup D$ outside
the tip pair of $D'$.
\item For two primaries at $S$, join a vertex of one common pair
to a vertex of the other.
\end{itemize}
These give $6h+4\binom d2$ distinct pairs. None is a gap, a tip
or a shadow pair within this group, by the description of the
common pairs. Each has a five-edge witness consisting of $S$
and the two diamonds used to define it. This extends to seven
edges by adding an unused primary if possible, and otherwise an
unused secondary. A long pair lies outside $P_1(L)$ by $5+1=6$,
and cannot be a long pair of another group by $5+7=12$.

We now assign weights in units of $1/31$. A contribution is added to the
weight on the specified pair. Thus a pair may receive more than one
contribution.
\begin{itemize}
\item Give $31$ to every shadow pair and to every secondary tip.
\item Give $29$ to the tip of each diamond component left by itself.
For each $T$ give $29$ to each tip and $1$ to its mark, if any.
\item In a simple group distribute $28$ between the two gaps in any
nonnegative proportions. Give $26$ to each extendible gap.
\item Give $2$ to every long pair.
\end{itemize}

\begin{lemma}\label{lem:clean12}
For every such distribution the sum $w_L(p)$ of the contributions
at $p$ satisfies
\[
 0\le w_L(p)\le31,\qquad \sum_p w_L(p)\ge92e(L).
\]
The support is contained in $P_1(L)\cup P_2(L)\cup P_3(L)\cup P_5(L)$.
\end{lemma}

\begin{proof}
A shadow pair receives only its $31$ units. A secondary tip has
witnesses of sizes two, three and five. It has no competing
contribution, by $2+2=4$, $3+3=6$ and $5+7=12$ applied across
groups. No unused gap is a charged tip, by the choice of the
secondaries and the exclusion of pairs of $T$. An extendible gap
cannot be long by $5+7=12$. A gap of a simple group can receive
at most $28+2$.

The remaining contributions come from tips and marks of
three-edge components, tips of diamonds left by themselves,
and long pairs. There is at most one contribution of each size
$29,1,2$, by the same three forbidden sums. If all three occurred, they would come from distinct groups
and give $2+3+7=12$. Thus the weight is at most $31$ in all cases.
The indicated witnesses give the support.

A three-edge component contributes at least $7\cdot31+2\cdot29+1=276$,
a diamond left by itself contributes $5\cdot31+29=184$, and a
simple group contributes $8\cdot31+28=276$. Consider any other
rooted group. Its shadow has size $3+5d+5h$. Before counting long
pairs, the excess over $92$ times the edge count is
\[
 31(3+5d+6h)+26(2d-h)-92(1+2d+2h)=1+23d-24h .
\]
If $d+h\le2$, then $(d,h)$ is $(0,0),(1,1)$ or $(2,0)$ and this
is nonnegative. Otherwise the long pairs raise the excess to
\[
 1+23d-12h+8\binom d2\ge 1-d+8\binom d2\ge0,
\]
since $h\le2d$. Summing over the groups proves the result.
\end{proof}

\subsection{Restoring tight four- and six-sets}\label{sec:blockrules}

Let $G$ be admissible for twelve. For a tight set
$C\subseteq G$ put $U(C)=\binom{V(C)}2\setminus P_{\le2}(C)$.

\begin{lemma}\label{lem:small-block-capacity}
If $e(C)=4$, then $|U(C)|\le4$. If $e(C)=6$, then $|U(C)|\le12$.
\end{lemma}
\begin{proof}
Put $j=e(C)$ and let $a$ be the number of components under
adjacency along a pair. The shadow has $2j+a$ pairs. In the
incidence forest of Lemma~\ref{lem:branch-forest} applied to $C$,
each component with $t$ edges has degree $(2t+1)+(t-1)=3t$.
Restrict the pair vertices to $P_{\le2}(C)$. The forest has $3j$
edges and $a+|P_{\le2}(C)|$ vertices, so
$3j\le a+|P_{\le2}(C)|-1$. Adding this to
$2j+a\le |P_{\le2}(C)|$ gives $2|P_{\le2}(C)|\ge5j+1$.
For $j=4,6$ this gives at least $11,16$ pairs, respectively.
\end{proof}

Choose a maximal collection $\mathcal B$ of pairwise edge-disjoint
tight six-sets. In the system $M$ left after their removal, choose
a maximal collection $\mathcal A$ of pairwise edge-disjoint tight
four-sets. Let $L$ remain after both removals. Thus $M$ has no
tight six-set and $L$ also has no tight four-set. We refer to
the members of $\mathcal A,\mathcal B$ as four- and six-edge
\emph{blocks}, respectively. Write $A\in\mathcal A$ and
$B\in\mathcal B$. A block contains a pair if its vertex set
contains it. Let $I$ be the set of pairs contained in any block.

Two blocks are adjacent if they contain a common pair. They can
have only one such pair. No two six-edge blocks are adjacent, by
$6+6=12$, and a four-edge block has at most one neighbour in
$\mathcal A$, by $4+4+4=12$. We call $A$ \emph{paired} if it has
such a neighbour, and \emph{isolated} otherwise.

We carry out the count in two cases. The second will be needed
in Section~\ref{sec:peelK}.
In case I we use the weights of Lemma~\ref{lem:clean12}.
In case II we assume in addition that $G$ is admissible for
$K=12m$, $m\ge2$, and that no tight $24$-set is contained in a
tight $36$-set. The weights for this case will be constructed in
Section~\ref{sec:clean24}.

We measure weights in units of $1/N$. In this count each pair
receives a nonnegative integer number of units, at most $N$.
The table bounds the contributions to $w_L$. The entry $2\rho$ is the
total for the two gaps of a simple group.
\[
\begin{array}{c|rrrrrr}
 & N &\text{mark of }T& 2\rho &\text{extendible gap}
 &\text{long pair}&\text{other pairs}\\ \hline
 \mathrm{I} &31&1&28&26&2&0\\
 \mathrm{II}&150&0&150&150&30&3
\end{array}
\]
A shadow pair or diamond tip of $L$
may receive up to $N$ units. A gap with a secondary is counted
as a diamond tip, with no further contribution as a gap.
The only other contributions are those on the indicated marks,
gaps and long pairs of Section~\ref{sec:clean12}, and in case II
a contribution of at most three on each of certain further pairs,
called \emph{additional pairs}. We require the following property in
case II. If a block contains an additional pair, it contains no
shadow pair of $L$, no gap (even one of weight zero) and no long
pair with a positive contribution. If it is a four-edge block,
none of its pairs is covered by an edge in a six-edge block.

For a simple group consider its two gaps. For each gap contained
in a four-edge block but in no six-edge block, choose a four-edge
block containing it, preferring one that has a witness of size
at most two for it. If exactly one gap has a chosen block, put
$2\rho$ on the other gap. If neither does, split equally.

If both have chosen blocks, call the common three-edge witness
a \emph{link} between these blocks. Start with $\rho$ at each end.
If a chosen block has a witness of size at most two for its gap,
move its $\rho$ to the other end. Both moves are made if both
ends qualify. The two blocks are distinct and nonadjacent. Indeed, if
one block contained both gaps, the three-edge witness would meet
it in at least three vertices. If the blocks were adjacent, the
same would hold on joining the witness to their tight union of
size eight. Both are impossible by Lemma~\ref{lem:tight}\ref{it:join}.

\begin{lemma}\label{lem:return}
Under these conditions put $w(p)=N$ for $p\in I$ and
$w(p)=w_L(p)$ otherwise. Then
\[
 \sum_p w(p)-\sum_p w_L(p)\ \ge\
 \begin{cases}
  92(e(G)-e(L)) &\text{in case I},\\
  450(e(G)-e(L)) &\text{in case II}.
 \end{cases}
\]
\end{lemma}

\begin{proof}
We give the estimates for the two cases together. Thus
$N=(31,150)$, $\rho=(14,75)$ and $\lambda=(2,30)$ is the
bound for a long pair. Arithmetic and inequalities on these
ordered pairs are coordinatewise.

Counting $N$ for every pair of every block gives
$N(15|\mathcal A|+28|\mathcal B|)$. To get the actual gain we
must subtract the old weight on $I$ and $N$ for each occurrence
of a pair after its first. We assign this cost to the blocks.
It suffices to keep the cost at a four-edge block at most
$(97,450)$ and that at a six-edge block at most $(316,1500)$.
Indeed these are $15N-4g$ and $28N-6g$, respectively, where
$g=92$ or $450$.

For each pair of $I$, assign its old weight to its six-edge block if there
is one. Otherwise assign it to a four-edge block containing it,
using the chosen block for each end of a link. In the accounting
we record each link as two charges of $\rho$ and then carry out
the transfers just described. Thus we count the link as incident
with both blocks even if one end finally receives zero.

For the common pair of two adjacent four-edge blocks, each
pays $N/2$. If a pair of $B$ belongs to one or two four-edge
blocks, choose one of them, say $A$, and call $(A,B)$ a
\emph{contact} on this pair. There is one further cost of $N$,
even when the pair belongs to three blocks. Split it as follows.
\begin{itemize}
\item If $B$ has at most two contacts or the pair is outside $U(A)$,
then $B$ pays $N$.
\item Otherwise $A$ pays $N$ if the pair is outside $U(B)$.
\item In the remaining case $A$ pays $(10,50)$, increased to
$(12,50)$ if the contact pair carries a long-pair contribution.
The rest is paid by $B$.
\end{itemize}
This accounts for all repetitions, since a pair occurs in at most
two four-edge blocks and at most one six-edge block.

A positive contribution from a mark of $T$, an extendible gap or
a gap of a simple group is a \emph{three-edge charge}. We count
at a block only those charges assigned to it, before transfers.
The only simple groups giving three-edge charges at $A$ are the
links incident with it. Each pair has at most one three-edge
charge, by Section~\ref{sec:clean12} and $3+3=6$.

In case II we need two bounds on long pairs. A four-edge block
$A$ contains at most five long pairs. A six-edge block $B$ with
at least two contacts contains at most three.
Indeed start with $A$ in the first case, and with $B$ and two
four-edge blocks at distinct contacts in the second. The latter
blocks are distinct since two blocks share at most one pair.
The two starting sizes are $4$ and $14$.

Suppose there are six or four long pairs, respectively. Take a
five-edge witness for each of them except the last, for which we
take a seven-edge witness. These witnesses lie in $L$ and are
pairwise edge-disjoint by Lemma~\ref{lem:tight}\ref{it:outside}, since
$6+5+7\le K$. They are also disjoint in edges from all blocks.
Each meets the original $A$ or $B$ in at least a pair. This
suffices even if a long pair of $B$ is itself a contact pair.
Join the witnesses in order. We reach
\[
 4+4\cdot5=24\quad\text{or}\quad 6+2\cdot4+2\cdot5=24,
 \qquad\text{then}\qquad 24+5+7=36.
\]
For $K=24$ or $36$ we reach the forbidden size, and for $K>36$
we obtain the excluded nested sets.

\smallskip
\noindent\emph{Six-edge blocks.}
At most five pairs of $B$ are shadow pairs of $L$, at most two
have a two-edge witness in $L$, and at most one has a three-edge
charge. In fact witnesses of the same size $j\in\{1,2,3\}$ on
different pairs are edge-disjoint by Lemma~\ref{lem:tight}\ref{it:outside}.
We cannot join $6/j$ of them to $B$. Also a shadow pair excludes
all long-pair contributions, by $6+1+5=12$. The two witnesses
are disjoint since the pairs are distinct.

With one or two contacts there is at most one shadow pair of
$L$ and no two-edge witness in $L$, by $6+4+1+1=12$ and
$6+4+2=12$. Thus with at most two contacts, including none,
the cost is at most
\[
  2N+2\rho+\max\{5N,28\lambda\}=(245,1290).
\]
Here the first term pays either for two-edge witnesses or for
contacts. The last term pays for shadow pairs or for all long and
additional pairs.

Now suppose that $B$ has at least three contacts. No contact pair
has a two-edge witness in its opposite block $A$, by $6+4+2=12$
using a different contact. There is at most one single edge
covering a pair of $B$ in $L$ or covering a contact pair in its
opposite $A$. Indeed, given two such edges, take a contact avoiding
both sources and use $6+4+1+1=12$. This works even when the two
edges cover the same pair. Conversely, one edge outside $B$ cannot
cover two different pairs of $B$. Such a single edge again
excludes all long-pair contributions, even when it comes from a
block, by $6+1+5=12$.

Except for this possible single edge, every contact at which
$B$ pays a positive amount uses a different pair of $U(B)$.
There are at most twelve by Lemma~\ref{lem:small-block-capacity}.
If a single edge occurs, the cost is at most
\[
  N+2\rho+12(21,100)=(311,1500).
\]
In case II, if there are additional pairs, their total cost is
at most $28\cdot3<150$ and replaces the three-edge charge.

Suppose there is no such single edge. In case I allow two units
on each of the $28$ pairs. A contact costing $B$ more than $19$
costs $21$ and has no long-pair contribution, so these two units
cover the difference. The total is at most
$28+2\cdot28+12\cdot19=312$. Here $28$ is the largest possible
three-edge charge.

In case II at most three long pairs occur, as proved above.
The cost is at most $12\cdot100+150+3\cdot30<1500$, again allowing
all additional pairs in place of the three-edge charge.

\smallskip
\noindent\emph{Four-edge blocks.}
After paying for its possible neighbour in $\mathcal A$, a block
$A$ has $(97,450)$ available if isolated and $(163/2,375)$ if
paired. A pair of $A$ cannot have a two-edge witness in $L$, by
$4+2=6$ in $M$. For the same reason $A$ contains at most one
shadow pair of $L$, by $4+1+1=6$.

Let $s$ count the shadow pairs of $L$ assigned to $A$. Of the
contacts at which $A$ pays, let $x$ count those at which it pays
part of $N$, and $y$ those at which it pays all of $N$. Put
$b=x+y$. Let $z$ count the ends of links at $A$ whose pairs
belong to $U(A)$, and $t$ the opposite ends whose cost is
transferred to $A$. The link cost is $\rho(z+t)$. All $b$
contact pairs and $z$ link pairs are distinct members of $U(A)$.
Indeed, no link pair is in a six-edge block, and two different
links cannot use the same gap. Thus
\[
 x+y+z\le4.
\]

We give the restrictions on $s,x,y$ once. Each of the $y$ contacts
has a one- or two-edge witness in the opposite six-edge block.
When $b\ge2$ it cannot have a two-edge witness there, by
$4+6+2=12$ with another contact. When $b\ge3$, we have
$s+y\le1$ by $4+6+1+1=12$, choosing a contact different from
the two sources. The same sum gives $y=0$ if $b=2$ and $s=1$.
Consequently, if $a$ bounds a partial payment, the cost of
the assigned shadow pairs and the contacts is at most
\[
 \begin{cases}
 2N & (b\le2),\\
 N+4a & (b\ge3).
 \end{cases}
\]
Here $a=(12,50)$ in general, and $a=(10,50)$ in the absence of
long-pair contributions at $A$. In the first line with $s=1$
and $b=2$ we used $2a\le N$.

In particular, if no pair of $A$ is covered in $L$ or in an
opposite six-edge block, the bound improves to
$\max\{N,4a\}$. The term $N$ is needed for $b=1$, when the
opposite block may still supply a two-edge witness. For $b\ge2$
we have $y=0$.

Suppose first that $A$ has no three-edge charge. We consider long
and additional contributions on all pairs of $A$, wherever assigned.
If there are none, the preceding bounds
give at most $(79,350)$. If there is a long-pair contribution,
its seven-edge witness excludes a
shadow edge in $L$ or in an opposite block, by $4+7+1=12$.
For an edge in $L$ the two pairs are distinct and we use
Lemma~\ref{lem:tight}\ref{it:outside}. For an additional pair we have the
same exclusion by hypothesis. The contacts therefore cost at
most $(48,200)$.

The long pairs together cost at most $15\cdot2$ in case I and
$5\cdot30$ in case II. If there is an additional pair, all such
pairs together cost at most $15\cdot3$ and there is no long-pair
contribution. Thus the costs including contacts are at most $(78,350)$,
which fit even the smaller allowances.

Now suppose that $A$ has at least one three-edge charge. There is
no additional pair and no positive long-pair contribution, even on
a pair assigned elsewhere, by $4+3+5=12$. For distinct
pairs the witnesses are disjoint by Lemma~\ref{lem:tight}\ref{it:outside}.
On the same pair the charges must come from different groups.
Likewise a charge from an extendible gap excludes every other
three-edge charge at $A$, by $4+5+3=12$.

When $A$ is paired, $4+4+3+1=12$ excludes any shadow edge
of $L$ and any single edge at an opposite contact. A shadow edge
is disjoint from the three-edge witness by Lemma~\ref{lem:tight}\ref{it:outside},
since a charged gap or mark is outside the shadow. The same
sum excludes a single edge
witnessing the opposite end of any incident link. In this case
take the link as the three-edge witness. Its opposite block is
not the paired neighbour, and the single edge joins the union
along the opposite gap.

Suppose first there is just one three-edge charge. Its cost,
including any transfer, is at most $2\rho=(28,150)$. Thus if
$A$ is paired, the cost is at most
$2\rho+\max\{N,4(10,50)\}=(68,350)$. The maximum includes
the full payment when $b=y=1$. If $A$ is isolated with
$b\le2$, it is at most $2\rho+2N=(90,450)$.

Let $A$ be isolated with $b\ge3$. For a link or a mark of $T$ the
cost is at most
\[
 \rho(z+1)+N+(4-z)(10,50)\le(89,450),
\]
since $z\le1$ and $t\le1$. For a mark of $T$ we use its
cost $1\le14$ in case I. There is no such charge in case II.
For an extendible gap in case I the
bound is $26+31+4\cdot10=97$. In case II we need
$150+150(s+y)+50x\le450$. Since $x+y\le4$ and $s+y\le1$,
only $s=1$, $x=4$ could fail. In fact $s=1$ rules out $x\ge3$.
Choose one of these partial payments. Its six-edge block has at
least three contacts, so we can join $A$ and two other four-edge
blocks to it. Add the five-edge witness of the gap and the shadow
edge counted by $s$. Both lie in $L$ and they are edge-disjoint by
Lemma~\ref{lem:tight}\ref{it:outside} applied at $A$, since the gap is outside
the shadow. This gives $6+3\cdot4+5+1=24$ edges. Two other
six-edge blocks counted by $x$ both meet $A$ in a pair and
increase the size to $36$, again impossible.

Finally, suppose that $A$ has at least two three-edge charges.
Only links and marks of $T$ remain. We claim that
\[
 y+t+s\le1,\qquad y+t+s=0\quad\text{if $A$ is paired}.
\]
The three-edge witnesses at $A$ are pairwise edge-disjoint by
Lemma~\ref{lem:tight}\ref{it:outside}, since the charged pairs are distinct.
For any unit counted in $y$ or $t$,
$4+3+3+2=12$ excludes a two-edge witness at the opposite block.
For a transfer use its link as one of the three-edge witnesses.
Thus each unit counted in $y+t+s$ supplies a single edge.
In the paired case all these edges have already been excluded.

Given two units, choose two three-edge witnesses, including the
links needed for the transfers among those units. Each single
edge meets the resulting ten-edge family in at least a pair,
and is outside that family. For an edge counted by $s$ this
last fact follows from the distinct pairs at $A$. If the two
single edges are distinct, we have $4+3+3+1+1=12$. They could
coincide only for two transfers from the same opposite block.
But the two opposite gaps are distinct. An edge covering both
would have all three vertices in the ten-edge family, contrary
to admissibility on eleven edges. This proves the claim.

Put $\eta=(1,0)$. The number of marks of $T$ assigned to $A$
is at most $15-z-x-y-s$, since the indicated pairs are distinct.
The cost is at most
\[
\begin{aligned}
 &\eta(15-z-x-y-s)+\rho(z+t)+(10,50)x+N(y+s)\\
 &\quad\le15\eta+4(\rho-\eta)+(N-\eta)=(97,450).
\end{aligned}
\]
Here $x+z\le4$, $(10,50)\le\rho$ and $\rho\le N-\eta$.
For a paired block the last term is absent, giving $(67,300)$.
This proves all the required bounds.
\end{proof}

\begin{proof}[Proof of Theorem~\ref{thm:twelve-upper}]
Use case I of Lemma~\ref{lem:return} and divide the resulting
weights by $31$. By Lemma~\ref{lem:clean12} their sum is at least
$92e(G)/31$. Every pair of $I$ has a witness of size four or six.
Outside $I$ only a long pair can receive weight without a witness
of size at most three, and its contribution is $2/31$.

In fact, for any family $\mathcal D$ of pairwise edge-disjoint
tight six-sets in $G$ we have
$92e(G)+4|\mathcal D|\le31|P_{\le6}(G)|$.
Indeed, extend $\mathcal D$ to the maximal family $\mathcal B$
at the outset. Each of its members costs at most $312$ units
in case I, four less than the allowance of $316$.
\end{proof}

\section{Larger multiples of twelve}

To bound $\pi(12m)$ for $m\ge2$, we first reduce the problem to
assigning weights to a smaller class of systems. The reduction
works with any integer $d\ge2$ in place of twelve.

\subsection{Reduction to smaller multiples}\label{sec:packet-transfer}

For integers $d\ge2$ and $m\ge1$ put $K=dm$ and
$h(a)=\lceil a/2\rceil$. Call $G$ \emph{residual} for $d,m$ if
it is admissible for both $d$ and $K$ and contains no nested
sequence of tight sets of sizes
\[
 dh(a),d(h(a)+1),\ldots,da\qquad(1\le a<m).
\]
For $d=12$ and $m\ge2$ we also require that no tight $18$-set lie
in a tight $24$-set. All weights below are extended by zero to
pairs outside the system on which they are defined.

\begin{theorem}\label{thm:packet-transfer}
Fix $d,m$ as above. Suppose $c>0$, $0\le\alpha<1$ and $L\ge0$
satisfy, for every integer $a\ge1$,
\begin{equation}\label{eq:packet-numerical}
 (1-\alpha)\left(\binom{d h(a)+2}{2}
             +2d\,\mathbf 1_{\{a=2\}}-L\right)-1\ge cda .
\end{equation}
Suppose we can assign to each residual $G$ weights
$w_G(p)\in[0,1]$ supported on $P_{\le K}(G)$ with
$\sum_p w_G(p)\ge c e(G)$, subject to the following condition.

Let $G\subseteq R\subseteq H$, where $G$ is residual and $H$
is admissible for $K$. Let $B\subseteq H\setminus R$ be a tight
$da$-set with $1\le a<m$ and put $U=V(B)$.
If every set of $d$ edges of $R$ uses more than $d$ vertices outside
$U$, then
\begin{equation}\label{eq:packet-overlap}
 \left|\left\{p\in\binom U2:w_G(p)>\alpha \text{ or } p\in P_1(R)\right\}\right|\le L .
\end{equation}
Then every $H$ admissible for $K$ satisfies
$|P_{\le K}(H)|\ge c e(H)$. In particular $\pi(K)\le 1/(2c)$.
\end{theorem}

We use the following consequence of Lemma~\ref{lem:tight}\ref{it:outside}.
\begin{claim}\label{cl:packet-external}
In the setting of \eqref{eq:packet-overlap}, a witness $J$ of size
$j<d$ in $R$ for $p\in\binom U2$ satisfies $V(J)\cap U=p$.
Witnesses for distinct pairs in $\binom U2$ are edge-disjoint if
their sizes sum to at most $d$. Consequently one cannot choose distinct
pairs in $\binom U2$ whose witnesses have sizes below $d$ summing to $d$.
\end{claim}
\begin{proof}
Apply Lemma~\ref{lem:tight}\ref{it:outside} to $B$, noting that
$da+d\le K$. For the last assertion, the chosen witnesses would
be pairwise edge-disjoint and use at most $d$ vertices outside $U$.
\end{proof}

\begin{proof}[Proof of Theorem~\ref{thm:packet-transfer}]
For $m=1$ use the weights on $H$ itself. Let $m\ge2$. Apply the
procedure of Section~\ref{sec:choose}, using ordinary choices and,
only for $d=12$, the second variation. The remaining $G$ has no
tight $d$-set, hence is admissible for $d$. It is residual by the
stopping rule. When $d=12$ and $m=2$, admissibility itself excludes
a tight $24$-set.

Use Lemma~\ref{lem:restore} with $w=w_G$. At an ordinary step,
$|X_i|=dh(a_i)+2$, with $|D_i|\ge2d$ when $a_i=2$.
For the second variation $\binom{20}{2}\ge\binom{14}{2}+24$.
Thus in all cases
\[
 |C_i|\ge\binom{dh(a_i)+2}{2}+2d\,\mathbf 1_{\{a_i=2\}}.
\]
By Lemma~\ref{lem:restore} we can use \eqref{eq:packet-overlap}
with $R=H_i$ and $B=B^i_{a_i}$. At most $L$ pairs of $C_i$ have
$v_i(p)>\alpha$. Raising the weights on $\bigcup_i C_i$ to one
therefore gives
\[
 |P_{\le K}(H)|\ge c e(G)+
 \sum_i\big((1-\alpha)(|C_i|-L)-1\big)
 \ge c e(G)+cd\sum_i a_i=c e(H),
\]
by \eqref{eq:packet-numerical}. Apply Theorem~\ref{dp}.
\end{proof}

For the numerical checks below, the left side of
\eqref{eq:packet-numerical} minus its right side is increasing in
$h=h(a)\ge2$ when $a=2h$, since its successive difference is
$(1-\alpha)d(dh+(d+3)/2)-2cd>0$ for
$d\ge 6$, $c\le 3$ and $\alpha\le 1/5$.
For a fixed $h\ge 2$ the more demanding choice is $a=2h$.
It therefore suffices to check $a=1,2,4$.

Here is a first application. It gives a weaker bound than
Theorem~\ref{thm:sixmultiples} for $m\ge2$ but needs only the
value of $\pi(6)$.

\begin{theorem}
For every integer $m\ge 1$,
\[
   \pi(6m)\le \pi(6)=\frac{61}{330}<\frac{3}{16}.
\]
\end{theorem}
\begin{proof}
Take $d=6$, $c=165/61$, $\alpha=0$ and $L=5$.
The indicator of $P_{\le 3}(G)$ has weight at least $c e(G)$ by
Theorem~\ref{packing} at parameter six and the known value of
$\pi(6)$~\cite{GKLPS}. This is immediate also when
$G$ is empty. Each pair counted in \eqref{eq:packet-overlap} has a
witness of size one, two or three in $R$. By
Claim~\ref{cl:packet-external} the chosen sizes have no subsum six,
so there are at most five by the observation in
Section~\ref{sec:restore-six}.
For $a=1,2,4$, the left sides of \eqref{eq:packet-numerical}
are $22,34,85$, respectively, each at least $17a>6ca$.
Theorem~\ref{thm:packet-transfer} gives the result.
\end{proof}

\begin{lemma}\label{lem:packet-twelve}
Let $K=12m$ with $m\ge2$. Suppose that for each residual $G$
for $12,m$ there are weights
$w_G(p)\in[0,1]$, supported on $P_{\le K}(G)$, with total weight at
least $c e(G)$, where $0<c\le 3$. Suppose also that all pairs outside
$\bigcup_{j\in\{1,2,3,4,6\}}P_j(G)$ have weight at most $1/5$.
Then $\pi(K)\le 1/(2c)$.
\end{lemma}
\begin{proof}
Use $d=12$, $\alpha=1/5$ and $L=11$. For each pair counted in
\eqref{eq:packet-overlap} choose one witness in $R$ of size
$1,2,3,4$ or $6$. These are precisely the positive proper divisors
of twelve. By Claim~\ref{cl:packet-external} the chosen sizes have
no subsum twelve, so there are at most eleven by the observation in
Section~\ref{sec:restore-six}. For $a=1,2,4$ the left sides of
\eqref{eq:packet-numerical} are $63$, $411/5$ and $1251/5$,
respectively, each at least $36a$.
Apply Theorem~\ref{thm:packet-transfer}.
\end{proof}

\subsection{Weights at primary diamonds}\label{sec:clean24}

Let $K=12m$ with $m\ge2$, put $r=K/4$ and write $D=D_K$.
In this subsection $L$ is admissible for $K$, has no tight four-
or six-set, and contains no nested sequence of tight sets of sizes
\[
 12\lceil a/2\rceil,\ 12(\lceil a/2\rceil+1),\ \ldots,\ 12a
 \qquad(1\le a<m).
\]
In particular $L$ is admissible for twelve. Put
$\varepsilon=1/(2D+1)$ and $c=3-\varepsilon$.
We have $D\ge D_{24}=41715$.

First count the pairs in $P_{\le2}(L)$.
A three-edge component accounts for at least nine pairs and a
diamond component whose tip is outside the shadow accounts for six.
A root accounts for three, but a primary at that root accounts
for only five, since its tip has already been counted. There are
no other repetitions, by $2+2=4$. The question is how to recover
one unit for each primary. We use a separate copy of the
construction of Section~\ref{sec:diamond-lower} for each of them.

\begin{lemma}\label{lem:clean24}
There are weights $w_L(p)$, in units of $1/150$, supported on
$P_{\le K/2}(L)$ with
\[
 0\le w_L(p)/150\le1,\qquad \sum_p w_L(p)/150\ge c\,e(L).
\]
The contributions in these units satisfy the numerical bounds in
row II of Section~\ref{sec:blockrules}. We may split the weight
of a simple group equally in the absence of blocks. If $L$ is
obtained by the indicated removals from a system admissible for
twelve, we may follow the rule there.
\end{lemma}

The extra exclusion at a block in case II will be verified in
Section~\ref{sec:peelK}.

At each root $S$ take one formal copy of the construction of
Section~\ref{sec:diamond-lower} for each primary $D_0$ at $S$.
The copies share only the root. In this copy identify the first
diamond with $D_0$ and its attachment pair with the tip of $D_0$.
The root and the two new vertices of $D_0$ now have images in $L$.
Whenever a common pair is identified with two formal vertices,
fix either order.

Consider a diamond $x$ of level $j\ge2$ only if all its ancestors
have been found in $L$. Then its attachment vertices already have
images. The root and the ancestors have $q=2j-1$ edges. Call the
image of the attachment pair a \emph{request of size $q$}. If a
diamond component of $L$ has this tip, use it for $x$, mapping the
two new vertices to its common pair. Otherwise leave the request
\emph{unfilled}. The test is made even if the component has already
been used. We prove below that requests are genuine pairs and that
no component can be used twice.

Process the odd sizes $3,5,\ldots,K/2-1$ in increasing order
at all primaries, in any order within each size. After each size
stop at a given primary if the number of unfilled requests
\emph{at that size} is at least
\[
 \begin{array}{c|ccc}
 q&3&5&\ge7\\ \hline
 \text{number needed to stop}&1&5&50 .
 \end{array}
\]
Thus the two requests of size three are just the gaps, and we
continue only if both secondaries are present. The next twelve
requests in this copy are the six long pairs from each secondary in
Section~\ref{sec:clean12}.

After size five there is one more choice at each root with at
least two primaries, at least one of which continues to size
seven. Choose one such primary and any other primary there.
Take one long pair joining their common pairs and make one extra
request of size five on it. It does not affect the stopping rule
and gives rise to no further requests. If filled, regard the two
chosen primaries as the parents of this extra diamond.

\begin{lemma}\label{lem:even-path}
Suppose a system is admissible for $K$ and has no nested sequence
of the sizes excluded at the start of this subsection. A tight set of
positive even size $s<K$ cannot be enlarged by two edges and at
most two vertices at each step through size $\min\{K,2s+8\}$.

In particular, let $q,u$ be odd with $9\le q\le K/2-1$ and
$1\le u\le\max\{q,11\}$. Suppose a tight $q$-set can be enlarged
in this way through size $\min\{K-1,4q+25\}$. A fixed tight
$u$-set meeting it in at least two vertices cannot remain
edge-disjoint from every set in this sequence whose size is
at most $K-u$.
\end{lemma}
\begin{proof}
Reaching $K$ is forbidden, and every earlier set is tight by
admissibility. Put $a=\lceil s/12\rceil$. Since $s$ is even,
$12a\le s+10$, so $12(2a-1)\le 2s+8$. If $2s+8<K$, we have
$2a-1<m$ and obtain all sizes $12a,12(a+1),\ldots,12(2a-1)$
in one nested sequence, again impossible.

For the second assertion put $s=q+u$ and $T=\min\{K,2s+8\}$.
As $K\ge24$, we have $s\le K-2$. The integer $T-u$ is odd and
\[
 q\le T-u\le K-1,\qquad T-u\le2q+u+8\le4q+25.
\]
We therefore reach $T-u$ exactly in steps of two. Joining the
fixed set at each step would give the forbidden sequence from
$s$ through $T$.
\end{proof}

We use this obstruction to show that the requests give distinct
pairs, with one possible exception.

\begin{lemma}\label{lem:distinct}
The diamonds used are distinct components. Distinct requests give
distinct pairs, except possibly for a gap of a simple group and
a request of size five, both unfilled. Every request lies outside
$P_1(L)$, and one of size at least seven lies on no three-edge
component.

Each request of size $q$ has a tight witness of size $q$. By adding
two edges at a time we can extend this witness through size seven
for $q=5$, through 23 for $q=7$ and through $\min\{K-1,4q+25\}$
for $q\ge9$. For the extra request we can reach nine.
\end{lemma}
\begin{proof}
We argue by induction over the requests in the order just given.
The requests at size three and their secondaries were dealt with
in Section~\ref{sec:clean12}. Suppose we have reached a request of
size $q\ge5$ without reusing a component.

Its witness consists of the root and the images of the ancestor
diamonds, or the root and the two primaries for the extra request.
These edges are distinct by induction. Each diamond, taken after its
parents, adds at most two vertices, so tightness holds by admissibility.
We may add other diamonds already found in the same copy, parents
before children, retaining tightness below $K$. At size five the
other secondary takes us to seven. For the extra request we can add
the two secondaries of the primary continuing to seven and so
reach nine.

For later sizes let $f_q$ be the number filled at size $q$ in
this copy. Reaching seven means $f_5\ge8$, so that we have
at least $1+2(1+2+8)=23$ edges. Each filled request of size
$q$ gives at least $2q$ requests if we process the next size.
Join either new vertex to any of the $q$ vertices of the witness
other than the attachment vertices. The ideal generated by
the endpoints is precisely that of the new diamond. Hence
the formal pairs are distinct for different diamonds, and none is
reserved in that ideal. It follows that $f_7\ge10\cdot8-49=31$
if we reach nine. Thereafter $f_q\ge2(q-2)f_{q-2}-49$ whenever
we continue. In particular $f_q\ge f_{q-2}+4$ for $q\ge9$ by
induction. Thus $f_{q-2}\ge 2q+12$ whenever we reach $q\ge9$,
since $f_7\ge31$. We have at least $1+2f_{q-2}\ge4q+25$ edges
available, as claimed.

We first compare requests at the same root. On any set of
previously found diamonds closed under taking parents,
the formal vertices have distinct images whenever the root and
these diamonds have fewer than $K$ edges. Indeed, the edges are
distinct by induction, and $i$ formal diamonds with the root give
$2i+1$ edges on $2i+3$ formal vertices. Any identification violates
admissibility. Apply this to the witness
of the current request together with the root and the ancestors
of any previously used diamond at this root, including that
diamond. The total number of edges is at most
\[
 q+(q+2)-1\le K-1 .
\]
Here the root is common and the earlier request may have the
same size as the current one. The same bound works for two
request witnesses. In the formal construction the requested
pair has distinct endpoints and is neither a shadow pair nor an
earlier attachment pair. This holds also for the extra request.
Pairs in different copies use at least one vertex outside the
common root, and the extra pair uses one in each of two copies.
Thus these distinctions hold for their images as well.

For different roots the witnesses so far are edge-disjoint.
For $q=5$ the request cannot coincide with another of size five,
or with a filled or extendible gap, by $7+5=12$. Indeed, both
kinds of gaps have five-edge witnesses. The request is outside the shadow by
$5+1=6$. It may coincide with an unfilled gap of a simple
group. In that event there is no diamond component with this
tip, by the definition of a simple group.

Let $q\ge7$. Suppose the pair is covered by an edge outside the
root and all components used so far at this root, lies on a
three-edge component, or was requested at another root at size
$j\le q$. In each case take the
corresponding odd witness of size $j$, where $j=1$ or $3$ in
the first two cases. It is disjoint in edges from the entire
copy used for the extensions above. At $q=7$ and $j\le5$, extend the
first witness to $12-j$ and join the second to it. If $q=j=7$,
both copies admit extensions to $23$. Take first $11$ and $13$
edges and then $17$ and $19$ edges in the same extensions.
This gives nested sets of sizes $24$ and $36$. The first size
suffices if $K=24$, the second if $K=36$, and otherwise the
two sizes give the excluded sequence for $a=3$.

For $q\ge9$ keep the second witness fixed. Since
$s=q+j\le2q\le K-2$, Lemma~\ref{lem:even-path} with $u=j$
applies. The first witness can reach $\min\{K,2s+8\}-j$,
contrary to that lemma.

These arguments exclude every primary tip by its covering edge
and every other previously used tip by the request at which it
was used. A diamond component with the required tip is unique
by $2+2=4$. This completes the induction.
\end{proof}

\begin{proof}[Proof of Lemma~\ref{lem:clean24}]
We now use units of $1/150$. Give $150$ to each pair of
$P_{\le2}(L)$. For the unfilled requests proceed as follows.
\begin{itemize}
\item Give $150$ to each extendible gap. For a simple group
divide $150$ between the two gaps as in the statement.
\item Give $30$ to each unfilled request of size five, including
the extra request, unless the pair is the tip of a diamond in
a three-edge component.
\item Give $3$ to each unfilled request of size at least seven.
These are the additional pairs of Section~\ref{sec:blockrules}.
\end{itemize}
There are no other contributions.

An unfilled gap does not belong to $P_{\le2}(L)$. A request of
size at least five is outside the shadow. If unfilled, the only
possible two-edge witness is in a three-edge component, which
we have excluded for a positive contribution. By
Lemma~\ref{lem:distinct} the only remaining coincidence is
between a gap of a simple group and an unfilled request of size
five. If either gap of this group belongs to a four-edge block,
this coincidence is impossible. Join to the block the common
three-edge witness of the gaps, then the five-edge witness along
the coincident pair. The latter is at a different root and all
three families are edge-disjoint, contradicting $4+3+5=12$.
Otherwise each gap receives $75$ and $75+30\le150$. In
particular this check includes the extra request and does not
depend on how far the other copy grows. The support assertion
follows from $q\le K/2-1$.

At each primary we need to make
up the $150$ units lost at its tip, subject to the allowance
$150\varepsilon$ per edge. If we stop at size three, the two
gaps together receive at least $150$. If we stop at size five
and some request of that size in the copy is filled, every
five-edge witness in that copy extends to nine edges. Thus none
of its unfilled requests of size five is a pair of vertices of a
three-edge component, by $9+3=12$. We obtain at least
$5\cdot30=150$.

If no request in that row is filled, all twelve pairs are
available except possibly one. Indeed, the root, the primary
and its two secondaries form a tight seven-set. Two different
pairs in it cannot be tips in the same three-edge component
by Lemma~\ref{lem:tight}\ref{it:outside}. For tips in two different such
components use two edges of the first and three of the second,
giving $7+2+3=12$. This again gives at least $150$ units.
Stopping at any larger size gives at least $50\cdot3=150$.

Now consider a copy for which the stopping threshold is never
attained. Let $n$ be the number of its diamonds found in $L$,
including the primary. For any missing diamond choose a minimal
missing member of its ideal. Its ancestors were all found, so
it gave an unfilled request. By Lemma~\ref{lem:descendants},
one unfilled request accounts for at most $4D/31$ missing
diamonds at size five and at most $29D/1904$ at later sizes.
There are no unfilled gaps in this copy, and at least eight
requests at size five were filled. Since $2\varepsilon D<1$,
\[
 300\varepsilon\frac{4D}{31}<30,\qquad
 300\varepsilon\frac{29D}{1904}<3 .
\]
Counting a missing diamond more than once only increases the
bound on the loss. The contributions from this copy are therefore
at least
\[
 300\varepsilon(D-n)
 =150\bigl(1-\varepsilon(1+2n)\bigr).
\]

By Lemma~\ref{lem:distinct} the only edge counted more than once
in these allowances can be a common root. If $t\ge2$ copies at one root reach the end
without stopping, the excess allowance is $150(t-1)\varepsilon$,
where $t\le3$. We made the extra request at this root.
If filled, its two edges were not counted in any copy and
supply the required allowance. If unfilled, it contributes
$30>300\varepsilon$, since its witness extends to nine and
so misses every three-edge component on that pair.

Thus, writing $p_0$ for the total number of primary diamonds,
the contributions outside $P_{\le2}(L)$ sum to at least
$150(p_0-\varepsilon e(L))$. Since
$|P_{\le2}(L)|\ge3e(L)-p_0$, we obtain
$\sum_p w_L(p)\ge150(3-\varepsilon)e(L)$.
\end{proof}

\newpage
\subsection{Completing the upper bound}\label{sec:peelK}

\begin{lemma}\label{lem:peelK}
Let $K=12m$, $m\ge2$, and $c=3-1/(2D_K+1)$. Suppose $G$ is
admissible for $K$ and has no nested sequence of tight sets of sizes
$12\lceil a/2\rceil,12(\lceil a/2\rceil+1),\ldots,12a$
for any $1\le a<m$. Suppose also that no tight $18$-set is
contained in a tight $24$-set. Then there are weights
$w_G(p)\in[0,1]$ supported on $P_{\le K/2}(G)$ of total weight
at least $c e(G)$. They are at most $1/5$ outside
$\bigcup_{j\in\{1,2,3,4,6\}}P_j(G)$.
\end{lemma}

\begin{proof}
The case $a=1$ excludes tight twelve-sets. Thus $G$ is admissible
for twelve. No tight $24$-set lies in a tight $36$-set, by
admissibility if $K=24,36$ and by $a=3$ otherwise.
Choose the blocks and $L$ as in Section~\ref{sec:blockrules}.
The hypotheses of Lemma~\ref{lem:clean24} hold for $L$. Use its
weights with the rule for simple groups in Section~\ref{sec:blockrules}.

We verify the one remaining condition of Lemma~\ref{lem:return}.
Suppose a block $C$ with $b=4$ or $6$ edges contains an additional
pair $p$. Its witness in $L$ has odd size $7\le q\le K/2-1$ and
admits the extensions in Lemma~\ref{lem:distinct}. Suppose $C$
contains a shadow pair of $L$, a gap (even one of weight zero)
or a long pair with a positive contribution. Take its witness in
$L$ of size $j=1,3$ or $5$, respectively. In the last two cases
this is a request, so in all cases the pair differs from $p$ by
Lemma~\ref{lem:distinct}. If $b=4$, we also allow as the witness
a single edge of a six-edge block covering any pair of $C$,
even $p$, and put $j=1$.

Keep the $j$-edge witness fixed. We may join it and each extension
of the first witness to $C$ as long as the total is at most $K$.
Indeed, for distinct pairs the two witnesses are edge-disjoint
by Lemma~\ref{lem:tight}\ref{it:outside} with parameter $K$. An edge from a
six-edge block is disjoint from $L$ in any case.

If $q=7$, the total $b+7+j$ is even and at most $18$.
Extend the first witness to $18-b-j$ and then to $24-b-j$.
Both sizes are odd and at most $23$. This gives the forbidden
nested sets of sizes $18,24$, or reaches $K=24$.

If $q\ge9$, the block and the fixed witness form a tight set of
odd size $u=b+j\le11$. It meets the first witness in the pair
$p$. This contradicts Lemma~\ref{lem:even-path} applied to $G$.

Apply case II of Lemma~\ref{lem:return} and divide by $150$.
The resulting total is at least
$c e(L)+3(e(G)-e(L))\ge c e(G)$. The restored pairs have
witnesses of size four or six. Outside the five indicated
sets of pairs the only contributions are $30$ or $3$ before
division, hence at most $1/5$ afterwards.
\end{proof}

\section{Proofs of the main results}

\begin{proof}[Proof of Theorem~\ref{thm:main}]
If $3\nmid k$, apply Theorems~\ref{thm:lower} and~\ref{thm:upper}.
If $k\equiv6\pmod{12}$ and $k\ge8$, then $4\nmid k$ and $k=6m$
for $m\ge3$. Apply Theorems~\ref{thm:lower} and~\ref{thm:sixmultiples}.

For $12\mid k$ we have $\lfloor(k-2)/4\rfloor+1=k/4$.
Theorem~\ref{thm:even-lower} gives
\[
 \pi(k)\ge\frac{2D_k+1}{12D_k+4}.
\]
For $k=12$ this is $31/184$ since $D_{12}=15$. Theorems~\ref{thm:twelve-upper}
and~\ref{dp} give the matching upper bound.

Let $k=12m$ with $m\ge2$. Set $K=k$, $D=D_k$ and $c=3-1/(2D+1)$.
For each residual $G$, Lemma~\ref{lem:peelK} gives weights of total
at least $c e(G)$ supported on $P_{\le K/2}(G)$ and bounded by
$1/5$ outside $\bigcup_{j\in\{1,2,3,4,6\}}P_j(G)$. Since $c<3$,
Lemma~\ref{lem:packet-twelve} gives
\[
 \pi(k)\le\frac1{2c}=\frac{2D+1}{12D+4}.
\]
This proves all cases.
\end{proof}

\begin{samepage}
\begin{proof}[Proof of Corollary~\ref{cor:asymp}]
Let $r=k/4$ when $12\mid k$. Taking $B=\varnothing$ and keeping
only the term $\ell=i=1$ in \eqref{eq:count-ideals} gives
$F(j+1,1)\ge(4j-2)F(j,1)$. Together with the upper bound in the
proof of Theorem~\ref{thm:even-lower}, this gives
\[
 \prod_{j=1}^{r-1}(4j-2)\le F(r,1)\le D_k
       \le\sum_{j=1}^r 8^{j-1}j!\le r8^{r-1}r!.
\]
Hence $\log D_k=r\log r+O(r)$ by Stirling's formula. By Theorem~\ref{thm:main} the
difference from $1/6$ is $1/(36D_k+12)$, giving the asserted rate.
It decreases strictly since every $F(j,1)$ is positive. Each of
the three cases occurs infinitely often, and every convergent
subsequence has an infinite subsequence in one of them.
\end{proof}
\end{samepage}

\paragraph{Use of AI and formal verification.}
We used generative AI to develop the mathematical arguments,
prepare the manuscript and formalize the proofs in Lean~4.
The formalization includes Theorem~\ref{thm:main},
Corollary~\ref{cor:asymp} and a direct proof of the packing bound
in Theorem~\ref{packing}. The source files are available at
\begin{center}
  \small\url{https://github.com/Boyuan98/quadratic-bes-even-lean4}
\end{center}

\pdfbookmark[1]{References}{references}

\end{document}